\pdfoutput=1
\documentclass[11pt,letterpaper,reqno]{amsart}

\usepackage[svgnames]{xcolor}

\usepackage{tikz}
\usetikzlibrary{arrows.meta,positioning,decorations.pathreplacing,calc}

\colorlet{FigureInk}{black}
\tikzset{every picture/.append style={color=FigureInk}}

\usepackage{mathtools}
\usepackage[abbrev,lite,nobysame]{amsrefs}
\usepackage{amsthm,amsfonts,amsmath,amssymb}
\usepackage{hyphenat}
\usepackage{csquotes}
\usepackage{enumerate}
\usepackage[font=footnotesize,labelfont=bf]{caption}
\usepackage[colorlinks=true,linkcolor=NavyBlue,
citecolor=NavyBlue,urlcolor=NavyBlue]{hyperref}

\usepackage{indentfirst}

\usepackage[protrusion=true, tracking=true, expansion=true, kerning=true,spacing=true]{microtype}
\usepackage{bm}

\makeatletter
\AddToHook{cmd/appendix/before}{\def\cref@section@alias{appendix}}
\makeatother

\usepackage[scr=boondoxo]{mathalpha}
\usepackage{upgreek}

\usepackage{aliascnt}

\numberwithin{equation}{section}

\theoremstyle{plain}
\newtheorem{theorem}{Theorem}[section]

\newaliascnt{lemma}{theorem}
\newtheorem{lemma}[lemma]{Lemma}
\aliascntresetthe{lemma}

\newaliascnt{corollary}{theorem}

\aliascntresetthe{corollary}

\newaliascnt{proposition}{theorem}
\newtheorem{proposition}[proposition]{Proposition}
\aliascntresetthe{proposition}

\theoremstyle{plain}
\newaliascnt{definition}{theorem}
\newtheorem{definition}[definition]{Definition}
\aliascntresetthe{definition}

\theoremstyle{plain}
\newaliascnt{remark}{theorem}
\newtheorem{remark}[remark]{Remark}
\aliascntresetthe{remark}

\newaliascnt{example}{theorem}
\newtheorem{example}[example]{Example}
\aliascntresetthe{example}

\usepackage{cleveref}

\crefname{equation}{}{}

\crefname{theorem}{theorem}{theorems}
\Crefname{theorem}{Theorem}{Theorems}
\crefname{lemma}{lemma}{lemmas}
\Crefname{lemma}{Lemma}{Lemmas}
\crefname{corollary}{corollary}{corollaries}
\Crefname{corollary}{Corollary}{Corollaries}
\crefname{proposition}{proposition}{propositions}
\Crefname{proposition}{Proposition}{Propositions}
\crefname{definition}{definition}{definitions}
\Crefname{definition}{Definition}{Definitions}
\crefname{remark}{remark}{remarks}
\Crefname{remark}{Remark}{Remarks}
\crefname{example}{example}{examples}
\Crefname{example}{Example}{Examples}

\makeatletter
\renewcommand{\paragraph}{%
	\@startsection{paragraph}{4}{\parindent}%
	{-\parskip}%
	{-1em}%
	{\normalfont\normalsize\itshape\bfseries}%
}
\makeatother

\begin{document}

\title[MHD driven by degenerate forcing]{Controllability of incompressible MHD via degenerate magnetic forcing}

\author[N.~De Nitti]{Nicola De Nitti}
\address[N.~De Nitti]{Polytechnic University of Bari, Department of Mechanics, Mathematics and Management, Via E.~Orabona 4, 70125 Bari, Italy.}
\email[]{nicola.denitti@poliba.it}

\author[M.~Rissel]{Manuel Rissel}
\address[M.~Rissel]{ShanghaiTech University, Institute of Mathematical Sciences, 201210 Shanghai, China.}
\email[]{mrissel@shanghaitech.edu.cn}

\author[Z.~Xu]{Zhuo Xu}
\address[Z.~Xu]{ShanghaiTech University, Institute of Mathematical Sciences, 201210 Shanghai, China.}
\email[]{xuzhuo1@shanghaitech.edu.cn}


\begin{abstract}
We prove approximate controllability of three-dimensional incompressible magnetohydrodynamics, posed in a periodic box and driven only by degenerate magnetic forcing, which consists of a universally fixed potential and merely two spatially constant coefficients that are allowed to vary. The magnetic field control can be localized in a thin sheet of arbitrarily small volume, if one permits a one-dimensional velocity control with two vanishing components. In addition, the obtained controls remain effective in the vanishing viscosity and resistivity limits:  we show approximate controllability for ideal MHD and viscous and/or resistive MHD by means of the same control.
\end{abstract}

\maketitle

\tableofcontents

\newpage

\section{Introduction}\label{sec:intro}

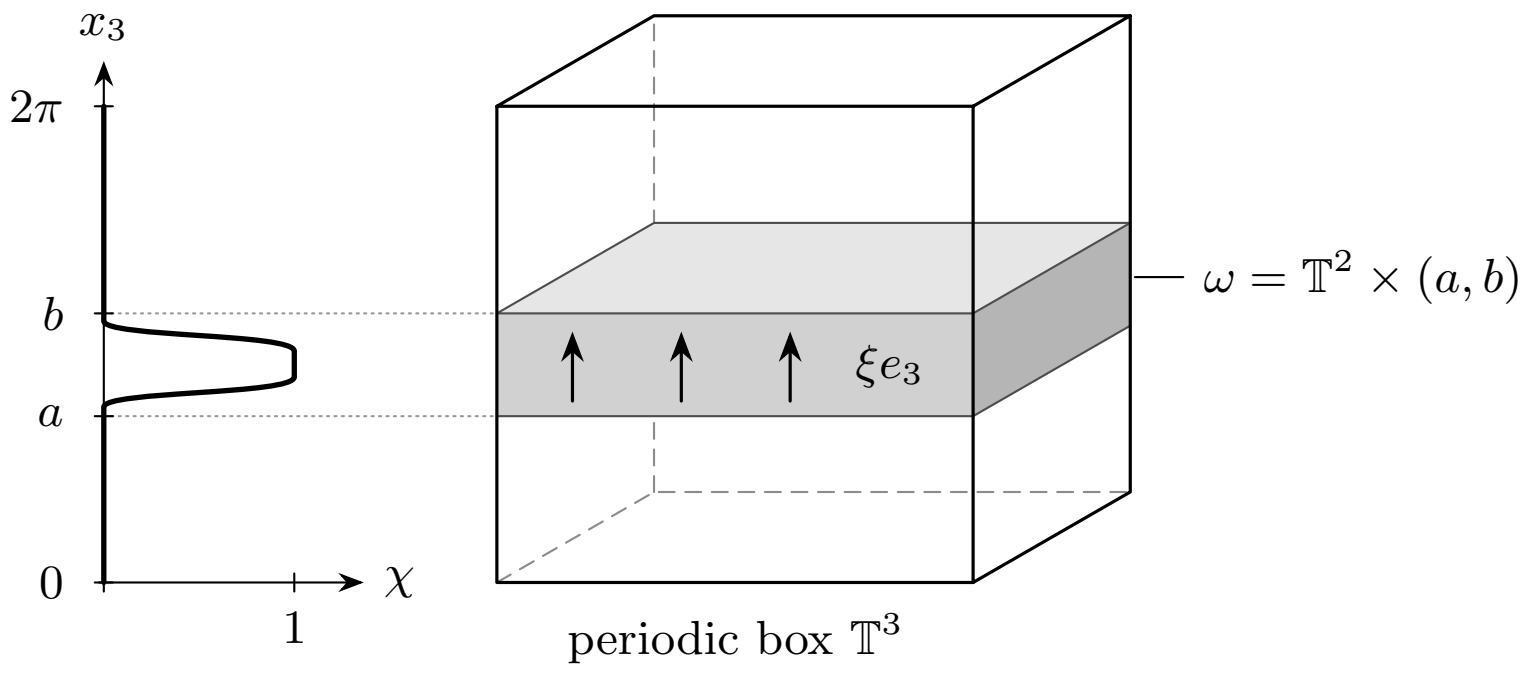
\begin{figure}[htbp]
\centering
\begin{tikzpicture}[x=1cm,y=1cm,>=Stealth,font=\footnotesize,
  color=FigureInk,line cap=round,line join=round]
  \draw[FigureInk!40,densely dotted] (.70,1.10)--(3.30,1.10)
                                        (.70,1.78)--(3.30,1.78);
  \draw[->] (.70,-.06)--(.70,3.45) node[above] {$x_3$};
  \draw[->] (.67,0)--(2.42,0) node[right] {$\chi$};
  \foreach \height/\tick in {0/0,1.10/a,1.78/b,3.15/2\pi}
    \draw (.64,\height)--(.76,\height) node[pos=0,left=2pt] {$\tick$};
  \draw (1.96,.06)--(1.96,-.06) node[below] {$1$};
  \draw[line width=1.0pt] (.70,0)--(.70,1.16)
    .. controls (.70,1.27) and (1.96,1.24) .. (1.96,1.36)
    --(1.96,1.53)
    .. controls (1.96,1.65) and (.70,1.62) .. (.70,1.73)
    --(.70,3.15);
  \begin{scope}[shift={(3.30,0)},x={(1cm,0cm)},y={(.33cm,.19cm)},z={(0cm,1cm)}]
    \draw[FigureInk!45,densely dashed] (0,0,0)--(0,3.15,0)--(3.15,3.15,0)
                                      (0,3.15,0)--(0,3.15,3.15);
    \fill[FigureInk!10] (0,0,1.78)--(3.15,0,1.78)--(3.15,3.15,1.78)--(0,3.15,1.78)--cycle;
    \fill[FigureInk!18] (0,0,1.10)--(3.15,0,1.10)--(3.15,0,1.78)--(0,0,1.78)--cycle;
    \fill[FigureInk!29] (3.15,0,1.10)--(3.15,3.15,1.10)--(3.15,3.15,1.78)--(3.15,0,1.78)--cycle;
    \draw[FigureInk!70] (0,0,1.10)--(3.15,0,1.10)--(3.15,3.15,1.10)
      (0,0,1.78)--(3.15,0,1.78)--(3.15,3.15,1.78)--(0,3.15,1.78)--cycle;
    \foreach \xpos in {.50,1.22,1.94}
      \draw[->,semithick] (\xpos,0,1.20)--(\xpos,0,1.66);
    \node at (2.60,0,1.43) {$\xi e_3$};
    \draw[semithick] (0,0,0)--(3.15,0,0)--(3.15,0,3.15)--(0,0,3.15)--cycle
      (3.15,0,0)--(3.15,3.15,0)--(3.15,3.15,3.15)--(3.15,0,3.15)
      (0,0,3.15)--(0,3.15,3.15)--(3.15,3.15,3.15);
    \node[below=2pt] at (1.58,0,0) {periodic box $\mathbb T^3$};
  \end{scope}
  \draw (7.52,2.02)--(7.84,2.02) node[right] {$\omega=\mathbb T^2\times(a,b)$};
\end{tikzpicture}
\caption{The control region $\omega$ (shaded) and the profile of a cutoff $\chi$, which depends only on $x_3$ and is supported in $\omega$. The arrows indicate the direction of the velocity control $\xi e_3$ in \eqref{equation:localizedcontrol} when $\alpha_0(t)>0$.}
\label{figure:geometry}
\end{figure}

This work concerns the approximate controllability of incompressible magnetohydrodynamics (MHD) in $\mathbb{T}^3 \coloneq \mathbb{R}^3/(2\pi\mathbb{Z})^3$:
\begin{equation}\label{equation:MHD}
	\begin{cases}
		\partial_t u - \nu \Delta u + u\cdot\nabla u  + \nabla p = B\cdot\nabla B + \xi e_3, \\
		\partial_t B - \rho \Delta B + u \cdot \nabla B - B\cdot\nabla u  = \eta, \\
		\nabla \cdot u = \nabla \cdot B = 0, \\
		(u, B)(0,\cdot) = (u_0, B_0).
	\end{cases}
\end{equation}
This system describes the evolution of an electrically conducting fluid with velocity $u$,
magnetic field $B$, and pressure $p$. In \eqref{equation:MHD}, the initial states~$u_0$ and~$B_0$ are divergence-free and of zero mean, the parameters $\nu, \rho \geq 0$ denote the viscosity and resistivity, respectively, and the dynamics are driven by highly degenerate forcing
\begin{equation}\label{equation:localizedcontrol}
	\xi(t,x) = \chi(x)\alpha_0(t), \quad  \eta(t,x) = \alpha_1(t)\nabla\times
	\left(\chi(x)\psi(\alpha_2(t),x)\right)
\end{equation}
or
\begin{equation}\label{equation:nonlocalizedcontrol}
	\xi(t,x) = 0, \quad
	\eta(t,x) = \alpha_1(t)\nabla\times\psi(\alpha_2(t), x),
\end{equation}
where $\psi$ is an effectively constructed universal potential, which depends at most on the choice of the control region and is independent of all imposed data. The actual controls $\alpha_0, \alpha_1, \alpha_2$ are scalar functions only of time. In \eqref{equation:localizedcontrol}, the function $\chi\colon\mathbb{T}^3\longrightarrow\mathbb{R}$ depends only on $x_3$ and is a smooth cutoff, nonnegative and not identically zero, which is supported in any given horizontal sheet $\omega$ (the cutoff used in our proofs is constructed in \Cref{section:background-flow}; see \eqref{equation:chi}); that is,
\begin{equation}\label{equation:controlregion}
	\omega \coloneq \mathbb{T}^{2} \times (a,b), \quad \operatorname{supp}(\chi) \subset \omega,
\end{equation}
for arbitrary $0 \leq a < b < 2\pi$ (see \Cref{figure:geometry}). In \eqref{equation:nonlocalizedcontrol}, the magnetic field control is not localized.

Given a suitable norm $\| \cdot \|$, the system is approximately controllable if, for every choice of divergence-free initial and target states of zero mean $(u_0,B_0)$ and $(u_1,B_1)$, every time $T>0$, and every $\varepsilon>0$, there exist controls $(\xi,\eta)$ such that the corresponding solution $(u,B)$ of \eqref{equation:MHD} satisfies
\[
    \|u(T,\cdot) - u_1 \| + \|B(T,\cdot)-B_1\| < \varepsilon.
\]
This is a global controllability notion: no smallness constraints are imposed on  $u_0-u_1$ and $B_0-B_1$.

The objective of this work is to address several natural questions. The first is whether MHD can be controlled only via electromagnetic forcing~\cite{Moffatt1991}. Another question is motivated by the small-diffusion regimes relevant to~MHD~turbulence: can the same controls steer the system to any prescribed neighborhood, uniformly for viscosity and resistivity ranging over bounded intervals containing zero? A third question is whether the full nonlinear MHD dynamics can be steered globally via highly degenerate forcing, and so to better understand nonlinear mechanisms that convert sparse inputs into rich dynamics.

\subsection{Main results and related literature}
We introduce the space of divergence-free $L^2$ vector fields with zero mean:
\[
	L^2_{\sigma} \coloneq \left\{ v\in L^2(\mathbb T^3;\mathbb R^3) \, | \,  \nabla \cdot v = 0 \mbox{ in } \mathcal D'(\mathbb T^3), \, \int_{\mathbb{T}^3} v(x) \, \mathrm d x = 0
	\right\},
\]
equipped with the norm from $L^2(\mathbb{T}^3;\mathbb{R}^3)$. Throughout, we normalize Lebesgue measure on $\mathbb{T}^3$ so that $\int_{\mathbb{T}^3} 1\, \mathrm d x = 1$. Moreover, we set $C^\infty_\sigma \coloneq
C^\infty(\mathbb{T}^3;\mathbb{R}^3) \cap L^2_\sigma$ and endow
\[
    H^k_\sigma \coloneq L^2_\sigma \cap H^k(\mathbb{T}^3;\mathbb{R}^3)
\]
with the standard Sobolev norm $\|\cdot\|_{H^k}$ for each $k \in \mathbb{N}_0$.

Our main result can now be stated as follows. It provides approximate controllability of \eqref{equation:MHD} with forcing \eqref{equation:localizedcontrol} or \eqref{equation:nonlocalizedcontrol}, independently of viscosity and resistivity parameters from bounded intervals.
\begin{theorem}\label{theorem:main1}
	Let $u_0,  B_0 \in H^4_\sigma$, $u_1, B_1\in H^3_{\sigma}$, $\nu_0,\rho_0 > 0$, $\varepsilon > 0$, and $T > 0$ be arbitrarily fixed. There are $\alpha_0,\;\alpha_1 \in L^2((0,T); \mathbb{R})$ and measurable $\alpha_2\colon[0,T] \longrightarrow [0,1]$ such that the solution $(u^{\nu,\rho}, B^{\nu,\rho})$ to the system \eqref{equation:MHD} with forcing \eqref{equation:localizedcontrol}~or~\eqref{equation:nonlocalizedcontrol} exists on $[0,T]$ for each $(\nu,\rho) \in [0, \nu_0]\times [0, \rho_0]$ and satisfies
	\begin{equation}\label{equation:controllabilityconstraint}
		\sup\limits_{(\nu,\rho) \in [0, \nu_0]\times [0, \rho_0]} \big(\|u^{\nu,\rho}(T, \cdot) - u_1\|_{H^3} + \|B^{\nu,\rho}(T, \cdot) - B_1\|_{H^3}\big) < \varepsilon.
	\end{equation}
\end{theorem}

\begin{remark}
	A natural question is that of exact controllability (to zero or to trajectories). While this is possible in the case of structurally less degenerate forcing, e.g., as in \cite{CoronMarbachSueur2020,Coron1996,Glass2000} for the Euler and Navier--Stokes systems in domains with boundaries, the present class of degenerate controls can obstruct exact controllability. We briefly discuss a negative result for the case $\nu = \rho = 0$ in \Cref{subsection:obstruction} and leave the answer open for the viscous case.
\end{remark}

\begin{remark}
	Our proof of \Cref{theorem:main1} shows that, for any integer $k \geq 0$ and targets $u_1, B_1\in H^k_{\sigma}$, one can obtain a corresponding version of \Cref{theorem:main1} for which in \eqref{equation:controllabilityconstraint} the $H^3$-norms are replaced by $H^k$-norms, as long as the initial states are chosen from $H^{\max\{k+1,4\}}_{\sigma}$.
\end{remark}

\begin{remark}
	To obtain a version of \Cref{theorem:main1} without the supremum being taken in \eqref{equation:controllabilityconstraint}, there is no need to require $H^4_{\sigma}$ initial states when $\nu, \rho > 0$ are fixed in \eqref{equation:MHD}. Indeed, using well-known smoothing effects that are available when $\nu, \rho > 0$, one can allow $L^2_{\sigma}$ initial data.  Such an extension of \Cref{theorem:main1} can be understood in terms of controlled Leray--Hopf weak solutions as follows. First, one evolves an uncontrolled Leray--Hopf weak solution on a short time interval, say on $[0,T_0]$ with small $0 < T_0 < T$, during which the state variables regularize. This regularized solution evaluated at time $T_0$ provides smooth initial data to which our proofs can be applied with $T$ replaced by $T-T_0$. See also \cite{CoronMarbachSueur2020,RisselWang2024,NersesyanRissel25} for some related situations where such an argument is used.
\end{remark}

\begin{remark}\label{remark:pressure}
Due to the pressure in the momentum equation of \eqref{equation:MHD}, and because the first cohomology space of $\mathbb{T}^3\setminus \omega$ is spanned by $(1,0,0)$ and $(0,1,0)$, a spatially constant force in the direction of $e_3$ can be replaced by a force supported in $\omega$. More precisely, as the measure on $\mathbb{T}^3$ is normalized, one can write
\begin{equation}\label{eq:pressure-localization}
  \alpha_0(t)e_3 =
  \frac{\chi(x)\alpha_0(t)}{\int_{\mathbb T^3}\chi(x)\, \mathrm d x}\,e_3
  +\nabla P(t,x)
\end{equation}
for some periodic function $P$.
\end{remark}

Controllability via degenerate forcing serves the goal of understanding nonlinear mechanisms that determine the behavior of complex flows from a small number of parameters.  A prominent line of research in this spirit is the Agrachev--Sarychev theory, which includes the works \cite{AgrachevSarychev2005,AgrachevSarychev2006} on approximate controllability of the Navier--Stokes system by finite-dimensional forcing that acts through a small and universal set of Fourier modes. Such controllability properties have relevance to questions in turbulence theory and are connected to the study of associated random dynamical systems \cite{HairerMattingly2006,Nersesyan2024,KuksinNersesyanShirikyan2020,Agrachev2014}. For fractional MHD, exponential mixing has been established with degenerate stochastic forcing acting only in the induction equation \cite{PengHuangZheng2020}. Recent advances on localized degenerate forcing only concerned $2$D settings for the Navier--Stokes \cite{NersesyanRissel25} and Boussinesq \cite{NersesyanRissel2025B} systems, motivating us in the present work to focus on the $3$D case for a complex fluid model, placing emphasis on the new question of constructing controls that remain effective in the vanishing diffusion limit. 

Let us further comment on known controllability results for MHD systems involving localized interior controls or boundary controls that are not of a particular degenerate structure. In the pioneering works \cite{BarbuEtal2005,Harvaneau2006} on local (small data) controllability properties of viscous and resistive incompressible MHD, the magnetic control forcing always contained a gradient term that could not be localized in physical space; truly localized magnetic forcing was achieved in \cite{Badra2014}. For global (large data) controllability, the first result \cite{Galan2013} also used non-localized magnetic field forcing and such issues were further treated by \cite{RisselWang2024} in the case of slip boundary conditions. Subsequent global controllability results for incompressible MHD with localized forcing can be found, for instance, in \cite{Liao2024} for the viscous and resistive case and in \cite{LiaoSueurZhang2026} for the viscous and non-resistive case. A similar issue appeared in \cite{RisselWang2021}, where global exact controllability for planar incompressible ideal MHD channel flows was achieved by using, in addition to boundary controls at two opposing walls, also a non-localized gradient forcing in the induction equation; a similar result with pure boundary controls was established subsequently in \cite{KukavicaNovackVicol2022}, under a necessary and sufficient condition on the data, and this line of research has been continued by \cite{KukavicaOzanski2026,Rissel25}.  In all of these works on global controllability via spatially localized controls, a central device is Coron's return method \cite{Coron1996,Coron95}, which was first applied mainly to incompressible Euler and Navier--Stokes systems; e.g., see also \cite{CoronMarbachSueur2020,Glass2000,FursikovImanuvilov1999,CoronFursikov96,Coron2007}. There have also been various local controllability results via forcing with vanishing components; e.g., see \cite{CoronLissy2014} for local nullcontrollability of the $3$D Navier--Stokes system under no-slip boundary conditions by a force with two vanishing components and \cite{Fernandez-CaraGuerreroImanuvilovPuel2006,Carreno2012,Montoya2020} for other results concerning Navier--Stokes and Boussinesq systems with $N-1$ scalar controls.

Our present study departs notably from previous results, in that we steer incompressible MHD mainly through the magnetic field, and even more, via degenerate controls as described in \eqref{equation:localizedcontrol}~or~\eqref{equation:nonlocalizedcontrol}. Our work also goes beyond the existing literature in that we construct controls that remain effective in the vanishing diffusion limit, emphasizing that diffusion is irrelevant for the described controllability mechanism. Our aim is to provide an entry point for subsequent studies on such questions for MHD. For instance, concerning both mathematical interest and practical applications, it seems important, and conceptually more difficult, to understand the case of degenerate boundary controls. Another direction that could be further explored in the MHD context is that of stabilization; e.g., see \cite{CoronXiang2021,Xiang2023} for recent progress for viscous Burgers and $2$D Navier--Stokes systems.

\subsection{Our approach and its connection to the literature}\label{subsection:literature}

We give a brief outline of the proof of \Cref{theorem:main1} and the construction of suitable universal profiles $\psi$ in \eqref{equation:localizedcontrol} or \eqref{equation:nonlocalizedcontrol}. Eventually, the profile $\psi$ will be fixed as a universal control mode for linear convection equations that are entirely unrelated to the imposed data in \Cref{theorem:main1}.

{\bfseries\itshape Step 1.}  We start with a divergence-free and zero mean velocity profile of the form (see \eqref{equation:ustar})
\begin{align*}
	u^{\star}(t, x) & = \int_0^t \Big[ \phi_1(s) \cos(x_1)e_2 + \phi_2(s) \sin(x_1)e_2 + \phi_3(s) \cos(x_2)e_3 \\
	& \quad + \phi_4(s)\sin(x_2)e_3 + \phi_5(s)\cos(x_3)e_1 + \phi_6(s)\sin(x_3)e_1 \Big] \, \mathrm d s.
\end{align*}
Here, $\phi_1, \dots, \phi_6 \in L^2((0,1);\mathbb{R})$ are universally fixed coefficients with pairwise disjoint dense countable sets of jump discontinuities (e.g., see \Cref{example:jumpprofiles}), forming an observable family in the sense used in \cite{Nersesyan2021}. In particular,~$u^{\star}$ is independent of all data in \Cref{theorem:main1}, and we can develop ideas from \cite{Nersesyan2021} to show approximate controllability of the linear auxiliary system (see \Cref{proposition:finite-dim_control})
\begin{equation}\label{equation:introductionW}
	\begin{cases}
		\partial_t W + (u^{\star} \cdot \nabla) W - (W \cdot \nabla) u^{\star} = \widetilde{\alpha}(t) \cos(x_1) e_2,\\
		W(0,\cdot) = 0.
	\end{cases}
\end{equation}
The problem \eqref{equation:introductionW} is connected to the induction equation in the MHD system~\eqref{equation:MHD} by formally setting the resistivity~$\rho$ to zero and linearizing $(u, B)$ around $(u^{\star}, 0)$. In contrast to \cite{Nersesyan2021,NersesyanRissel25,NersesyanRissel2025B}, where similar auxiliary systems were used, we can work here with a smaller number of control profiles, namely just $\cos(x_1) e_2$. 

{\bfseries\itshape Step 2.} To prepare an application of the return method, we translate controllability of \eqref{equation:introductionW} into controllability of a transport problem along a spatially constant flushing flow $\overline{y}$ that will be fixed via \Cref{theorem:convection}. To this end, we define the change of variables (see \eqref{equation:Psi})
\[
	\Psi(t,x) = \Phi^{u^{\star}} (\Phi^{\overline{y}}(x;t,1); 1,t),
\]
where $\Phi^X$ denotes the flow map of a vector field $X$, as defined in \eqref{equation:flow} below. By the method of characteristics, it follows as described in \Cref{lemma:ytransportnonlocalized} that $W(1,\cdot)$ coincides with the state $V(1,\cdot)$ reached at time $t=1$ by the solution to
\begin{equation}\label{equation:introlinind}
	\begin{cases}
		\partial_t V + (\overline{y} \cdot \nabla) V  = - \widetilde{\alpha} \nabla \times \left( \sin(\Psi_1) \nabla \Psi_3\right),\\
		V(0,\cdot) = 0.
	\end{cases}
\end{equation}
Notably, the profile $(t,x) \mapsto \nabla \times \left( \sin(\Psi_1) \nabla \Psi_3\right) (t,x)$ is universal and independent of all data in \Cref{theorem:main1}, whereas the coefficient~$\widetilde{\alpha}\colon [0,1]\longrightarrow \mathbb{R}$ is the actual control and merely a function of time. Since \eqref{equation:introlinind} is linear, controllability from the zero initial state is equivalent to controllability from any state.

In the case that a  localized control of the form \eqref{equation:localizedcontrol} is desired in \Cref{theorem:main1}, another method of characteristics argument is carried out via \Cref{lemma:lineartransport_localizedcontrol}, which is inspired by \cite{NersesyanRissel25,NersesyanRissel2025B}.  In contrast, here the construction must provide a divergence-free control, as otherwise the auxiliary system cannot be related to the induction equation. To this end, we rely on the spatially constant choice of $\overline{y}$ and apply a cutoff to the vector potential of the magnetic field control.

In summary, we distinguish the following two constructions for the universal control profiles $\psi$ in \eqref{equation:localizedcontrol} or \eqref{equation:nonlocalizedcontrol}.
\begin{itemize}
	\item Concerning \Cref{theorem:main1} with an everywhere-supported magnetic field control of the form \eqref{equation:nonlocalizedcontrol}, we take $\overline{y} = 0$. 
	\item To obtain \Cref{theorem:main1} with a control of the form \eqref{equation:localizedcontrol}, the vector field~$\overline{y}$ must transport all information through the control zone and therefore cannot be trivial.
\end{itemize}

{\bfseries\itshape Step 3.}  It remains to relate the approximate controllability of the above discussed linear problems to the original MHD system. First, in the proof of \Cref{theorem:ctrlMag}, we use a hydrodynamic scaling argument in conjunction with the return method; this follows the spirit of the return method argument developed in \cite{Coron95} for a $2$D Navier--Stokes problem. In the present MHD case, we show how to steer the magnetic field approximately to any target in short time, such that the velocity is at the end of this time interval again near its initial state; in schematic notation, for all sufficiently regular divergence-free and zero mean vector fields $u_0$, $B_0$, and $B_1$: 
\[
	\binom{u_0}{B_0}
	\mathrel{\overset{\mbox{\scriptsize control}}{\rightsquigarrow}}
	\binom{u_0}{B_1},
\]
where $\rightsquigarrow$ with superscript \enquote{control} indicates that the solution to \eqref{equation:MHD} evolves approximately from the state on the left to the state on the right under active controls of the types \eqref{equation:localizedcontrol} or \eqref{equation:nonlocalizedcontrol}.
Second, in \Cref{therore:lcsMagVel}, we demonstrate how a well-prepared magnetic field of the type $\delta^{-1/2}\kappa$ can steer the velocity from $u_0$ in sufficiently small time $\delta > 0$ approximately to a state of the form
\[
	u_0 + \mathbb{P}[(\kappa \cdot \nabla)\kappa],
\]
where $\mathbb{P}$ is the Leray projection to $L^2_{\sigma}$ and $\kappa$ is any smooth divergence-free and zero mean profile we are free to choose. Schematically, 
\[
	\binom{u_0}{\delta^{-1/2}\kappa}
	\mathrel{\overset{
			\substack{\mbox{\scriptsize short}\\[-0.3ex]
				\mbox{\scriptsize time }\delta}
		}{\rightsquigarrow}}
	\binom{u_0 + \mathbb{P}[(\kappa \cdot \nabla)\kappa]}{\delta^{-1/2}\kappa},
\]
where $\rightsquigarrow$ with superscript \enquote{short time $\delta$} indicates that the solution to \eqref{equation:MHD} with zero controls $\eta \equiv 0, \xi \equiv 0$ evolves in a short time $\delta$ approximately to the indicated state, with an error that vanishes in $H^3 \times H^3$ as $\delta \longrightarrow 0$. Combining these building blocks in a finite iteration scheme, we can conclude the statement of \Cref{theorem:main1} for an arbitrarily short control time. Indeed, the system~\eqref{equation:MHD} can then be steered on short time intervals according to the following scheme:
\[
	\begin{aligned}
		\binom{u_0}{B_0}
		&\mathrel{\overset{\mbox{\scriptsize control}}{\rightsquigarrow}}
		\binom{u_0}{\delta_1^{-1/2}\kappa_1}
		\mathrel{\overset{
				\substack{\mbox{\scriptsize short}\\[-0.3ex]
					\mbox{\scriptsize time }\delta_1}
			}
		{\rightsquigarrow}}
		\binom{u_0 + \mathbb{P}[(\kappa_1 \cdot \nabla)\kappa_1]}{\delta_1^{-1/2}\kappa_1} \\[0.65em]
		& \mathrel{\overset{\mbox{\scriptsize control}}{\rightsquigarrow}}\binom{u_0 + \mathbb{P}[(\kappa_1 \cdot \nabla)\kappa_1]}{\delta_2^{-1/2} \kappa_2} \\[0.65em]
		& \mathrel{\overset{
				\substack{\mbox{\scriptsize short}\\[-0.3ex]
					\mbox{\scriptsize time } \delta_2}
			}{\rightsquigarrow}}
		\binom{u_0 + \mathbb{P}[(\kappa_1 \cdot \nabla)\kappa_1] + \mathbb{P}[(\kappa_2 \cdot \nabla)\kappa_2]}{\delta_2^{-1/2} \kappa_2}\\[0.65em]
		& \mathrel{\rightsquigarrow} \dots \mathrel{\rightsquigarrow}
		\binom{u_0 + \sum_{i=1}^N \mathbb{P}[(\kappa_i \cdot \nabla)\kappa_i] }{B_1},
	\end{aligned}
\]
where $N \in \mathbb{N}$ is sufficiently large, the times $\delta_1, \delta_2, \dots > 0$ are sufficiently small, and $\kappa_1, \dots, \kappa_N$ are smooth divergence-free and zero mean profiles chosen by \Cref{proposition:closspan} such that $u_0 + \sum_{i=1}^N \mathbb{P}[(\kappa_i \cdot \nabla)\kappa_i]$ is sufficiently close to $u_1$ in $H^3$.  To obtain the conclusion of \Cref{theorem:main1} for any (possibly large) time $T > 0$, we first drive the system sufficiently close to rest and implement a waiting stage; more details are given in \Cref{subsection:conclusion}.

\subsection{Obstruction to exact controllability}\label{subsection:obstruction}

 Our main result establishes approximate controllability of the MHD system \eqref{equation:MHD} for all choices of viscosity and resistivity parameters $\nu \geq 0$ and $\rho \geq 0$, respectively. In control theory, it is natural to ask for exact controllability to trajectories or null controllability. For smooth data, null controllability refers in the present context to the following objective: for all $u_0,  B_0 \in C^{\infty}_{\sigma}$ and $T > 0$, there exist $\alpha_0,\alpha_1 \in L^2((0,T); \mathbb{R})$ and measurable $\alpha_2\colon[0,T] \longrightarrow [0,1]$ such that the associated solution $(u^{\nu,\rho}, B^{\nu,\rho})$ to \eqref{equation:MHD} with forcing \eqref{equation:localizedcontrol}~or~\eqref{equation:nonlocalizedcontrol} satisfies
\begin{equation*}
	u^{\nu,\rho}(T, \cdot) = B^{\nu,\rho}(T, \cdot) = 0.
\end{equation*}

In the diffusive case $\nu > 0$ and $\rho > 0$, some classes of degenerate controls may permit exact controllability, which remains to be investigated. However, when $\nu = \rho = 0$, time-reversibility and a compactness argument provide many smooth divergence-free initial states that cannot be driven in any time $T > 0$ to the zero state by controls of the form \eqref{equation:localizedcontrol}~or~\eqref{equation:nonlocalizedcontrol}. To keep the presentation simple, we illustrate such an observation for the incompressible Euler system; this analysis extends directly to incompressible ideal MHD. Related obstructions for the Euler system under weaker regularity assumptions and for more general controllability objectives have been obtained for finite-dimensional controls in \cite{Nersisyan2010,Shirikyan2008} by using the Kolmogorov $\varepsilon$-entropy.

Assume that $d \in \{2,3\}$, $J \in \mathbb{N}$, and measurable $\psi_1, \dots, \psi_J \colon [0,1] \longrightarrow C^{\infty}(\mathbb{T}^d;\mathbb{R}^d)$ are fixed such that
\begin{equation}\label{equation:boundMm}
	M(m) \coloneq \sup\limits_{t \in [0,1], \, 1\leq j \leq J} \| \psi_j(t, \cdot)\|_{H^m} < \infty
\end{equation}
for all $m \in \mathbb{N}$. Let $E$ denote the Fr\'echet space of smooth divergence-free, zero-mean fields on $\mathbb T^d$. For $T>0$, let $\mathcal N_T\subset E$ be the set of all initial states $u_0 \in E$ for which there exist $\gamma_1, \dots, \gamma_J \in L^1((0,T);\mathbb{R})$ and measurable $\gamma \colon [0,T]\longrightarrow[0,1]$ such that the strong solution $u \in C^0([0,T]; H^3(\mathbb{T}^d; \mathbb{R}^d))$ to
\begin{equation}\label{equation:EulerDeg}
	\begin{cases}
		\partial_t u + u \cdot \nabla u + \nabla p = \sum_{j=1}^J \gamma_j(t) \psi_j(\gamma(t), x), \\ \nabla \cdot u = 0, \\ u(0, \cdot) = u_0
	\end{cases}
\end{equation}
satisfies $u(T, \cdot) \equiv 0$. If $u$ solves \eqref{equation:EulerDeg} with initial state $u_0$, then $v(t, x) \coloneq - u(T-t,x)$ satisfies $v(T, \cdot) = - u_0$ and solves with $\pi(t, x) \coloneq p(T-t,x)$ the problem
\[
\begin{cases}
	\partial_t v + v \cdot \nabla v +  \nabla \pi = \sum_{j=1}^J \gamma_j(T-t) \psi_j(\gamma(T-t), x), \\ \nabla \cdot v = 0, \\ v(0, \cdot) = 0.
\end{cases}
\]

Now, for each $u_0 \in \mathcal{N}_T$, there are $N \in \mathbb{N}$ and a trajectory $u$ issued from $u_0$ which is driven to rest in time $T$ by controls $\gamma, \gamma_1, \dots, \gamma_J$ such that
\begin{equation}\label{equation:estimateN}
	\sup\limits_{t \in [0,T]} \| u(t,\cdot)\|_{H^3} + \sum_{j=1}^J \|\gamma_j\|_{L^1} \leq N.
\end{equation}
Due to \eqref{equation:boundMm}, the force in \eqref{equation:EulerDeg} belongs to $L^1((0,T);H^m(\mathbb T^d;\mathbb R^d))$ for every $m \in \mathbb{N}$. Hence, as $v(0, \cdot) = 0$, the time-reversed trajectory $v$ is smooth in space and satisfies the following classical energy estimate
\begin{equation}\label{eq:euler-obstruction-energy}\begin{aligned}
	\frac{\mathrm d}{\mathrm d t} \|v(t, \cdot)\|_{H^m} & \leq C_m \| \nabla v(t, \cdot)\|_{L^{\infty}} \|v(t, \cdot)\|_{H^m} \\
	& + \| \sum_{j=1}^J \gamma_j(T-t) \psi_j(\gamma(T-t), \cdot)\|_{H^m}
\end{aligned}\end{equation}
for every integer $m\geq3$ and almost every $t\in[0,T]$. By the continuous embedding $H^3(\mathbb T^d;\mathbb R^d)\hookrightarrow W^{1,\infty}(\mathbb T^d;\mathbb R^d)$ and \eqref{equation:estimateN}, we have $\|\nabla v(t)\|_{L^\infty}\leq C N$. The forcing term in \eqref{eq:euler-obstruction-energy} is bounded by $M(m)\sum_{j=1}^J|\gamma_j(T-t)|$ due to \eqref{equation:boundMm}. Since $v(0,\cdot)=0$, Gr\"onwall's inequality and \eqref{equation:estimateN} yield
\begin{equation}\label{equation:hobounds}
	\sup\limits_{t \in [0,T]} \| v(t,\cdot)\|_{H^m} \leq N M(m)\operatorname{e}^{C_m N T} \eqcolon C_{m,N,T},
\end{equation}
and hence
\[
\|u_0\|_{H^m} \leq C_{m,N,T}
\]
for every integer $m\geq3$. Note that \eqref{equation:estimateN} imposes merely a bound on the $H^3$-norm of the trajectory $u$, while \eqref{equation:hobounds} provides bounds in all higher Sobolev norms with a constant that is independent of $u$; this relies on the assumption that $u(T, \cdot) \equiv 0$.

As a result, the set $\mathcal{N}_T$ is contained in a countable union of compact subsets of $E$, and thus the claim follows by Baire's category theorem. Indeed,
\[
\mathcal{N}_T \subset \bigcup_{N=1}^{\infty} K_{N,T}, \quad K_{N,T} \coloneq \Big\{ u_0 \in E \, \Big| \, 	\|u_0\|_{H^m} \leq C_{m,N,T} \mbox{ for all } m \geq 3 \Big\},
\]
where the compact Sobolev embeddings $H^{m+1}(\mathbb T^d;\mathbb R^d)\hookrightarrow H^m(\mathbb T^d;\mathbb R^d)$ and a diagonal argument imply for each $N \in \mathbb{N}$ that the closed set $K_{N,T}$ is a compact subset of $E$, having thus empty interior. Baire's theorem implies now that $\mathcal{N}_T$ is meagre. Since the zero state is an equilibrium of the uncontrolled incompressible Euler system, null controllability in time $\widetilde{T} > T$ can be achieved by steering the system to zero in time $T$ and then switching off the controls; that is, $\mathcal N_T\subset\mathcal N_{\widetilde T}$. Hence,
\[
\bigcup_{T > 0} \mathcal{N}_T \subset \bigcup_{T \in \mathbb{N}} \mathcal{N}_T,
\]
where the right-hand side is a countable union of meagre sets. Hence, the collection of non-nullcontrollable smooth states $E \setminus (\cup_{T > 0} \mathcal{N}_T)$ is dense in~$E$.

\section{Flushing flow}\label{section:background-flow}
	This section defines a flushing flow $\overline{y}$ which transports information from the whole domain through the control region, and which solves a suitably controlled incompressible Euler problem. This is part of the return method argument employed later in \Cref{theorem:ctrlMag}. To ensure such a flushing flow can be approximated by a MHD velocity under forcing of the type \eqref{equation:localizedcontrol}, we carry out a $3$D version of the construction in \cite{NersesyanRissel25,NersesyanRissel2025B,Rissel26} that provides a spatially constant $\overline{y}$. To begin with, we fix $l_1, l_2$ with $a < l_1 < l_2 < b$, where $a < b$ are the numbers from \eqref{equation:controlregion}. Moreover, we select any~$K \in \mathbb{N}$ with $8\pi/K < l_2 - l_1$ and define
	\begin{equation*}
		L_K \coloneq 2\pi K^{-1}\left(\frac{3}{4}\right)^{-1} = \frac{8\pi}{3K}.
	\end{equation*}
	Then, we cover $\mathbb{T}^3$ by overlapping $x_1x_2$-periodic cuboids $(\mathcal{O}_i)_{i\in\{1,\dots,K\}}$ obtained as translations of the reference cuboid
	\[
		\mathcal{O} \coloneq \mathbb{T}^{2} \times (l_1+L_K, l_1+2L_K) \subset \omega.
	\]
	More precisely, we choose
	\[
		\mathcal{O}_i \coloneq \mathbb{T}^{2} \times \left(\frac{3(i-1)L_{K}}{4}, \frac{3(i-1)L_{K}}{4} + L_{K}
		\right)
	\]
	for $i\in\{1,\ldots,K\}$, taking intervals in the third coordinate modulo $2\pi$. Furthermore, we fix a cutoff $\widetilde{\chi} \in C^{\infty}(\mathbb{T};[0,1])$ with
	\[
		\operatorname{supp}(\widetilde{\chi}) \subset (l_1+L_K, l_1+2L_K)
	\]
	and the following properties
	\begin{itemize}
		\item $\widetilde{\chi}(s) + \widetilde{\chi}(s + 3L_K/4) = 1$ for all $s \in (l_1+L_K,l_1+L_K+L_K/4)$,
		\item $\widetilde{\chi}(s) = 1$ for all $s \in [l_1+L_K + L_K/4, l_1+L_K + 3L_K/4]$.
	\end{itemize}
	Thus,
\begin{equation}\label{eq:cutoff-translates}
		\sum_{i=1}^K \widetilde{\chi}\left(s - \frac{3(i-1)L_{K}}{4} \right) = 1
\end{equation}
	for all $s \in \mathbb{T}$. Finally, we define 
	\begin{equation}\label{equation:chi}
			\chi(x) = \widetilde{\chi}(x_3)
	\end{equation}
	for all $x = (x_1, x_2, x_3) \in \mathbb{T}^3$. 
	
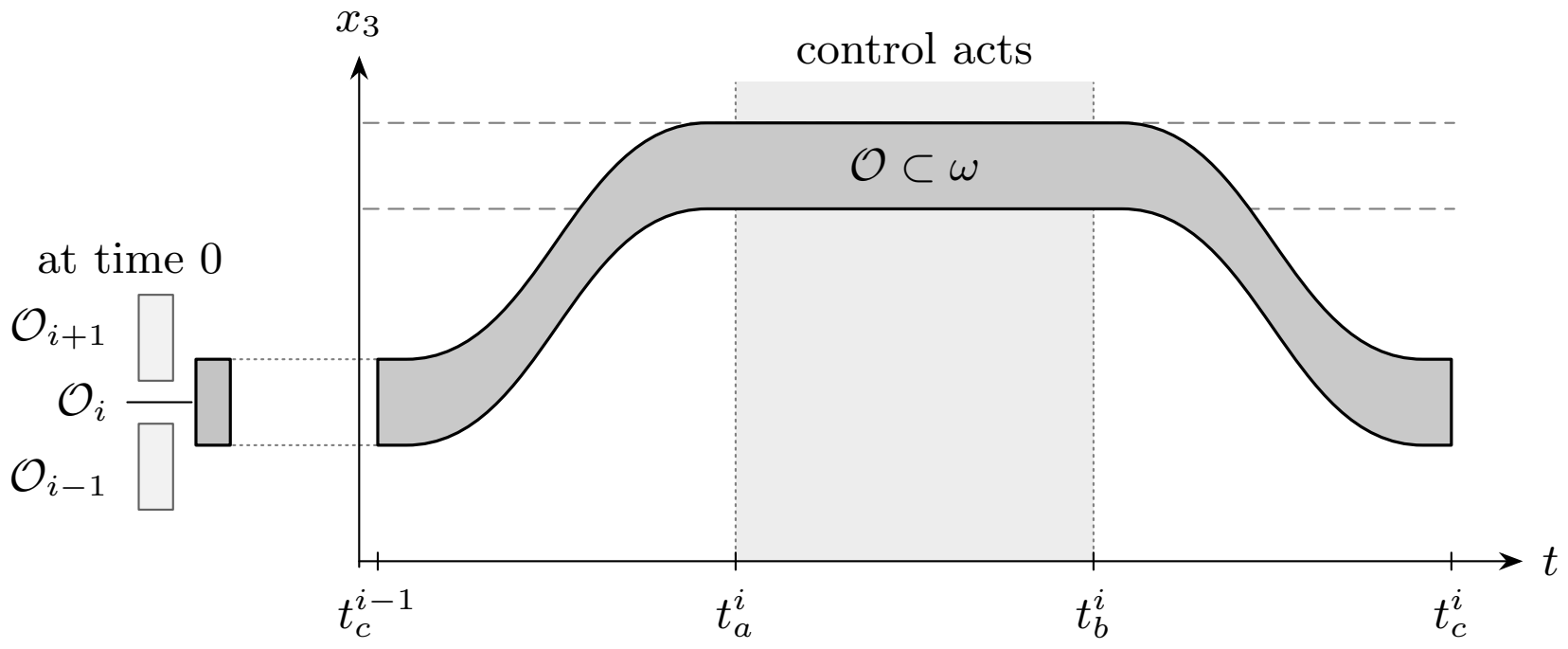
\begin{figure}[htbp]
\centering
\begin{tikzpicture}[x=1cm, y=1cm, >=Stealth, font = \footnotesize,
  color = FigureInk, line cap = round, line join = round]
  \node at (1.02,2.12) {at time $0$};
  \draw[FigureInk!62,fill=FigureInk!5] (1.08,.36) rectangle (1.32,.96);
  \draw[FigureInk!62,fill=FigureInk!5] (1.08,1.26) rectangle (1.32,1.86);
  \draw[fill=FigureInk!23,semithick] (1.48,.81) rectangle (1.72,1.41);
  \node[left] at (1.01,.57) {$\mathcal O_{i-1}$};
  \node[left] at (1.01,1.11) {$\mathcal O_i$};
  \node[left] at (1.01,1.62) {$\mathcal O_{i+1}$};
  \draw[thin] (1.00,1.11)--(1.45,1.11);
  \draw[FigureInk!50,densely dotted] (1.74,.81)--(2.75,.81)
                                     (1.74,1.41)--(2.75,1.41);
  \fill[FigureInk!7] (5.25,0) rectangle (7.75,3.35);
  \draw[FigureInk!50,densely dashed] (2.65,2.46)--(10.27,2.46)
                                     (2.65,3.06)--(10.27,3.06);
  \draw[FigureInk!50,densely dotted] (5.25,.04)--(5.25,3.34)
                                      (7.75,.04)--(7.75,3.34);
  \draw[fill=FigureInk!21,semithick]
    (2.75,.81)--(2.95,.81)
    .. controls (3.90,.81) and (4.10,2.46) .. (5.05,2.46)
    --(7.95,2.46)
    .. controls (8.90,2.46) and (9.10,.81) .. (10.05,.81)
    --(10.25,.81)--(10.25,1.41)--(10.05,1.41)
    .. controls (9.10,1.41) and (8.90,3.06) .. (7.95,3.06)
    --(5.05,3.06)
    .. controls (4.10,3.06) and (3.90,1.41) .. (2.95,1.41)
    --(2.75,1.41)--cycle;
  \node at (6.50,2.76) {$\mathcal O \subset \omega$};
  \node[above] at (6.50,3.34) {control acts};
  \draw[->] (2.62,-.04)--(2.62,3.53) node[above] {$x_3$};
  \draw[->] (2.62,0)--(10.75,0) node[right] {$t$};
  \foreach \time/\tick in {2.75/t_c^{i-1},5.25/t_a^i,7.75/t_b^i,10.25/t_c^i}
  \draw (\time,.06)--(\time,-.06) node[below] {$\tick$};
\end{tikzpicture}
\caption{The flushing flow on the time interval $[t_c^{i-1},t_c^i]$, shown in a vertical cross-section. The gray band is the image $\Phi^{\overline y}(\mathcal O_i;0,t)$ of the cuboid $\mathcal O_i$ (drawn for the case of an upward translation). It coincides with the reference cuboid $\mathcal O\subset\omega$ for $t \in [t_a^i,t_b^i]$, where the magnetic field control acts, and it returns to $\mathcal O_i$ at time $t_c^i$. Neighboring cuboids overlap by $L_K/4$.}
\label{figure:flushing}
\end{figure}

	The following theorem provides a return method background velocity $\overline{y}$ of the type required in this work. To formulate this result, let $\Phi^{X}$ denote the flow of a sufficiently regular vector field $X\colon[0,T]\times\mathbb{T}^3\longrightarrow\mathbb{R}^3$ with $T > 0$, that is,
	\begin{equation}\label{equation:flow}
		\begin{cases}
			\frac{\mathrm d}{\mathrm d t} \Phi^{X}(x; s, t) = X(t, \Phi^{X}(x; s, t)),\\
			\Phi^{X}(x; s, s) = x
		\end{cases}
	\end{equation}
	for $x \in \mathbb{T}^3$ and $s,t \in [0,T]$. 
	\begin{theorem}\label{theorem:convection}
	There exists a constant-in-space vector field $\overline{y} = (0, 0, \overline{y}_3) \in C^{\infty}_{c}((0,1); \mathbb{R}^3)$ with the properties
	\begin{itemize}
		\item $\overline{y}(t) = 0$ for all $t \in [0, t^0_c] \cup [t^K_c, 1]$,
		\item $\Phi^{\overline{y}}(x; 0, 1) = x$ for all $x \in \mathbb{T}^3$,
		\item $\Phi^{\overline{y}}(\mathcal{O}_i; 0, t) = \mathcal{O}$ for all $i \in \{1,\dots,K\}$ and $t \in [t^i_a, t^i_b]$,
		\item $\sum_{k=1}^K \chi\left( \Phi^{\overline{y}}\left(x; 0, r (t_b^k-t_a^k) + t_a^k \right)\right) = 1$ for all $x \in \mathbb{T}^3$ and $r \in [0,1]$,
	\end{itemize}
	where
	\begin{equation}\label{equation:timepartition}
		0 < t^0_c < t^1_a < t^1_b < t^1_c < t^2_a < t^2_b < t^2_c < \dots < t^K_a < t^K_b < t^K_c < 1
	\end{equation}
	denotes the equidistant partition of $[0,1]$ into intervals of length $(3K+2)^{-1}$. Moreover, denoting $\xi = \overline{y}_3'$, the function $\overline{y}$ solves the forced incompressible Euler equations
	\[
		\partial_t \overline{y} + \overline{y} \cdot \nabla \overline{y} + \nabla\overline{P} = (0,0,\xi), \quad \nabla \cdot \overline{y} = 0,
	\]
	where
	\[
		\overline{y} \cdot \nabla \overline{y} \equiv 0, \quad \nabla\overline{P} \equiv 0,
	\]
	and this system can be rewritten as
	\[
		\partial_t \overline{y} + \overline{y} \cdot \nabla \overline{y} + \nabla \overline{p} = \frac{\chi \xi}{\int_{\mathbb{T}^3} \chi(x) \, \mathrm d x} e_3, \quad \nabla \cdot \overline{y} = 0
	\]
	where
	\[
		\nabla \overline{p} = \left(\frac{\chi}{\int_{\mathbb{T}^3} \chi(x) \, \mathrm d x} - 1\right) \xi e_3,
	\]
	with $\overline{p}$ being periodic; see \Cref{remark:pressure}.
\end{theorem}
\begin{proof}
	We modify the construction that was used in \cite{NersesyanRissel25,NersesyanRissel2025B} for the $2$D setting.  That is, we fix $\theta \in C^{\infty}_c((0, (3K+2)^{-1}); \mathbb{R})$ with $\int_{\mathbb{R}} \theta(s) \, \mathrm d s = 1$ and set
	\[
		\overline{y}(t) \coloneq \frac{1}{4}\sum_{i = 1}^K (4l_1 + 4L_K - 3(i-1)L_K) ( \theta(t - t^{i-1}_c) - \theta(t - t^i_b) ) e_3 ,
	\]
	which has the desired properties (see \Cref{figure:flushing}).
\end{proof}

\section{Auxiliary linear problems}

Let $T > 0$ be fixed. We begin by recalling the notion of observable families from \cite{Nersesyan2021}, noting that a slightly weaker property of this type was first introduced in \cite[Definition 4.1]{KuksinNersesyanShirikyan2020}.
\begin{definition}
	A family of functions $(\phi_i)_{i\in\{1,\dots,n\}} \subset L^2((0,T); \mathbb{R})$, $n \in \mathbb{N}$, is called \emph{observable} whenever
	\[
		b(t) + \sum_{i=1}^n a_i(t) \phi_i(t) = 0 \mbox{ in } L^2(J; \mathbb{R}) \, \Longrightarrow \, a_1 \equiv \dots  \equiv a_n \equiv b \equiv 0 \mbox{ on } J
	\]
	for all non-degenerate intervals $J \subset (0,T)$,  $b \in C^0(J; \mathbb{R})$, and $a_1, \dots, a_n \in C^1(J; \mathbb{R})$.
\end{definition}

Observable families can be constructed explicitly by means of jump functions. For instance, the construction described in \cite{Nersesyan2021} and \cite{KuksinNersesyanShirikyan2020} provides the following class of examples.

\begin{example}\label{example:jumpprofiles}
	Let $(q_n)_{n \in \mathbb{N}}$ be an enumeration of $\mathbb{Q}\cap(0,1)$ with $q_l \neq q_k$ for $l \neq k$. Then, for each $j \in \{1,\dots, 6\}$ denote
	\[
		R_j \coloneq \left\{ r_{n,j} \, | \, n \in \mathbb{N} \right\}, \quad r_{n,j} \coloneq T ((q_n + j\sqrt{2}) - \lfloor q_n + j\sqrt{2} \rfloor).
	\]
	The sets $R_1,\ldots,R_6$ are pairwise disjoint and dense in $(0,T)$. An element in $R_l \cap R_k$  would imply $(l-k)  \sqrt{2} \in \mathbb{Q}$, which requires $l = k$. Now, define $\phi_j$ for each $j \in \{1,\dots, 6\}$ as the jump function
	\[
		\phi_j(t) = \sum_{n=1}^{\infty} 2^{-n} \big( \mathbb{I}_{[r_{n,j},T]}(t) - T^{-1} (T-r_{n,j}) \big).
	\]
	This series converges in $L^{\infty}((0,T); \mathbb{R})$ and, in particular, $(\phi_i)_{i\in\{1,\dots,6\}} \subset L^2((0,T); \mathbb{R})$. Moreover, for each $j \in \{1,\dots, 6\}$, the function $\phi_j$ has one-sided limits at every point of $(0,T)$, is continuous on $(0, T) \setminus R_j$, and has jump discontinuities on $R_j$. As explained in \cite[Section 3.3]{Nersesyan2021}, this implies that $(\phi_j)_{j\in\{1,\dots, 6\}}$ is observable. 
\end{example}

We now fix an arbitrary observable family $(\phi_i)_{i=1}^{6} \subset L^2((0,T); \mathbb{R})$ and the following six eigenfunctions of the Stokes operator
\begin{equation}\label{equation:X}
	\begin{aligned}
		X_1(x) & \coloneq \cos (x_1)e_2, &
		X_2(x) & \coloneq \sin (x_1)e_2, &
		X_3(x) & \coloneq \cos (x_2)e_3,\\
		X_4(x) & \coloneq \sin (x_2)e_3, &
		X_5(x) & \coloneq \cos (x_3)e_1, &
		X_6(x) & \coloneq \sin (x_3)e_1.
	\end{aligned}
\end{equation}
Further, we denote for all $t \in [0,T]$ the functions
\begin{equation*}
	\phi^{\star}_1(t) \coloneq \int_0^t \phi_1(s) \, \mathrm d s, \quad \dots, \quad \phi^{\star}_6(t) \coloneq \int_0^t \phi_6(s) \, \mathrm d s
\end{equation*}
and define the velocity field
\begin{equation}\label{equation:ustar}
	u^{\star}(t,x) \coloneq \sum_{i = 1}^6 \phi_i^{\star}(t) X_i(x),
\end{equation}
which is divergence-free and has zero spatial mean for all $t \in [0,T]$.  Moreover, we recursively define an increasing sequence of subspaces of $\bigcap_{s=0}^{\infty}H^s_{\sigma}$ by setting
\begin{equation}\label{equation:DefHi}
	\begin{aligned}
		\mathcal{H}_0 & \coloneq \operatorname{span}_{\mathbb{R}}\{X_1\}, \\ \mathcal{H}_{n+1} & \coloneq \mathcal{H}_n + \operatorname{span}_{\mathbb{R}} \left\{ \nabla \times (X \times X_i) \, | \, X \in \mathcal{H}_n, 1 \leq i \leq 6 \right\}
	\end{aligned}
\end{equation}
for all $n \in \mathbb{N}_0$. As shown in \Cref{proposition:uniondense}, the union $\cup_{i=0}^{\infty} \mathcal{H}_i$ contains an orthogonal basis of~$H^s_{\sigma}$ for any $s \geq 0$.

The proof of the following proposition largely resembles the argument presented in \cite[Sections 3.3 and 4]{Nersesyan2021}. One difference is that we consider below a linearized ideal magnetic induction equation. Another difference from \cite{Nersesyan2021} is that we employ below a one-dimensional forcing, thus, the control space is not spanned by the same Fourier modes used to construct the background velocity $u^{\star}$. This is meaningful here, as, unlike in \cite{Nersesyan2021}, we do not aim to use~$u^{\star}$ as a return method trajectory; if we did the latter, the return method would introduce a full velocity forcing without vanishing components.

\begin{proposition}\label{proposition:finite-dim_control}
	Given  any $T > 0$, $\varepsilon > 0$, $s \in \mathbb{N}_0$, and $W_1 \in H_{\sigma}^s$, there exists $\widetilde{\alpha} \in C^{\infty}_c((0,T);\mathbb{R})$ such that the solution to
	\begin{equation}\label{equation:W_deg_c}
			\partial_t W + (u^{\star} \cdot \nabla) W - (W \cdot \nabla) u^{\star} = \widetilde{\alpha}(t) \cos(x_1) e_2 \in \mathcal{H}_0, \quad
			W(0,\cdot) = 0
	\end{equation}
	satisfies
	\begin{equation}\label{equation:auxapproxcontrconstraint}
		\| W(T,\cdot) - W_1 \|_{H^s}  < \varepsilon. 
	\end{equation}
\end{proposition}
\begin{proof}
	Given $\tau \in [0,T]$ and any $s \geq 0$, let $R(t, \tau)\colon H^s_{\sigma} \longrightarrow H^s_{\sigma}$ be the resolving operator that assigns to $w_{\tau} \in H^s_{\sigma}$ the solution at time $t \in [0,T]$ to the problem
	\begin{equation}\label{equation:its}
		\partial_t w + (u^{\star} \cdot \nabla) w - (w \cdot \nabla) u^{\star} = 0, \quad w(\tau, \cdot) = w_{\tau}.
	\end{equation}
	Since $u^{\star}$ is divergence-free, the divergence of sufficiently regular solutions $w$ to \eqref{equation:its} is transported by $u^{\star}$ and, for divergence-free initial states, also the mean of $w$ is conserved, noting that
	\[
		\partial_t (\nabla \cdot w) + (u^{\star} \cdot \nabla) (\nabla \cdot w) = 0, \quad \frac{\mathrm d}{\mathrm d t} \int_{\mathbb{T}^3} w \, \mathrm d x = 0,
	\]
	which holds by approximation also for $L^2_{\sigma}$ initial states.  Since $u^{\star}$ is smooth with respect to the spatial variables, a direct Gr\"onwall argument implies that $R(t, \tau)$ restricts for each $\tau, t \in [0,T]$ to a bounded invertible operator $H^s_{\sigma} \longrightarrow H^s_{\sigma}$. As $(R(t, \tau))_{\tau}$ is a strongly continuous evolution family on $H^s_{\sigma}$,  for each $v \in H^{s+1}_{\sigma}$ we have
    \begin{equation}\label{eq:derivative-R}
		\frac{\mathrm d}{\mathrm d t} R(T, t)v = R(T,t) \mathcal{L}(t) v = R(T,t) \nabla \times (v \times u^{\star}(t)),
    \end{equation}
	where
	\[
		\mathcal{L}(t) v \coloneq (u^{\star}(t) \cdot \nabla) v - (v \cdot \nabla) u^{\star}(t).
	\]
	Indeed, one has
	\[
		\frac{R(T, t + h)v - R(T,t)v}{h} = R(T,t) \frac{R(t, t + h)v - v}{h} 
	\]
	and integrating in \eqref{equation:its} from $t$ to $t + h$ yields in $H^s$ the limit
	\[
		\lim\limits_{h \to 0}\frac{R(t, t + h)v - v}{h}  =  \lim\limits_{h \to 0} \frac{1}{h} \int_t^{t+h} \mathcal{L}(r) R(r,t+h)v\, \mathrm d r = \mathcal{L}(t)v, 
	\]
	where we used that $R(r,t+h)v\longrightarrow v$ in $H^{s+1}$, uniformly for $r$ between $t$ and $t+h$, by strong continuity. 
	
	Now, by the Duhamel principle, the solution $W$ to \eqref{equation:W_deg_c} evaluated at time $t=T$ can be written as
	\[
		W(T) = \mathcal{A}  \widetilde{\alpha},
	\]
	where the bounded operator $\mathcal{A}\colon L^2((0,T); \mathbb{R}) \longrightarrow H^s_{\sigma}$ is defined through the Duhamel integral
	\[
		 \mathcal{A}  \varphi \coloneq \int_0^T \varphi(t) R(T,t) X_1 \, \mathrm d t.
	\]
	By linearity, it thus remains to prove that $\operatorname{range}(\mathcal{A})$ is dense in $H^s_{\sigma}$, which by duality reduces to showing that $\operatorname{ker}(\mathcal{A}^*) = \{0\}$, where the Hilbert space adjoint $\mathcal{A}^*$ of $\mathcal{A}$ is given by
	\[
		(\mathcal{A}^*z)(t) = \langle R(T, t) X_1,  z \rangle_{H^s}.
	\]
	
	To show that $\operatorname{ker}(\mathcal{A}^*) = \{0\}$, we use the fact that $\cup_{i=0}^{\infty} \mathcal{H}_i$ is dense in $H^s_{\sigma}$ and inductively prove that $\langle R(T,t)X,z\rangle_{H^s}=0$ for every $t\in[0,T]$, $X\in\mathcal H_n$, and $z\in\operatorname{ker}(\mathcal A^*)$ for all integers $n \geq 0$.
	
	{\bfseries\itshape Induction base.} Let $z \in \operatorname{ker}(\mathcal{A}^*)$ be arbitrary. As $t \mapsto \langle R(T, t) X_1, z \rangle_{H^s}$  is continuous, it follows that $\langle R(T, t) X_1, z \rangle_{H^s} = 0$ for all $t \in [0,T]$. Plugging $t = T$ in that expression yields
	\[
			\langle X_1, z \rangle_{H^s} = 	\langle R(T, T) X_1, z \rangle_{H^s} = 0,
	\]
	hence $z \perp \mathcal{H}_0 = \operatorname{span}_{\mathbb{R}} \{X_1\}$. 
	
	{\bfseries\itshape Induction step.}  Let $n \in \mathbb{N}$ and assume that $\langle R(T, t) X, z \rangle_{H^s} = 0$ for every $t\in[0,T]$, $X\in\mathcal H_{n-1}$, and $z \in \operatorname{ker}(\mathcal{A}^*)$. Then, by \eqref{eq:derivative-R}, differentiating $t \mapsto \langle R(T, t) X, z \rangle_{H^s}$ yields
    \begin{equation}\label{eq:sum-phi-A}
		0 = \left\langle \frac{\mathrm d}{\mathrm d t}R(T, t) X, z \right\rangle_{H^s} = \sum_{i = 1}^6 \phi^{\star}_i(t)  A_i(t),
    \end{equation}
	where
	\[
		A_i(t) \coloneq \left\langle R(T,t) \nabla \times (X \times X_i) , z \right\rangle_{H^s}
	\]
    for all $i\in\{1,\ldots,6\}$. Since $X$ is a trigonometric polynomial, \eqref{eq:derivative-R} applies also to $\nabla\times(X\times X_i)$, so $A_i\in C^1([0,T])$. Each $\phi_i^\star$ is absolutely continuous with derivative $\phi_i$ almost everywhere. Differentiating \eqref{eq:sum-phi-A} therefore gives, for almost every $t \in (0,T)$, the equality
	\[
		0 = \sum_{i = 1}^6 \phi_i(t)  A_i(t) +  \sum_{i = 1}^6 \phi^{\star}_i(t) A_i'(t),
	\]
    where $A_1',\ldots,A_6'\in C([0,T];\mathbb R)$. Using the fact that $(\phi_i)_{i\in\{1,\dots,6\}}$ is an observable family, with $a_i=A_i$ and the continuous function $b=\sum_{i=1}^6\phi_i^\star A_i'$, it follows that
	\[
		A_1 \equiv \dots \equiv A_6 \equiv 0.
	\]
	Hence, for all $t \in [0, T]$ it holds
	\[
		\left\langle R(T,t) \nabla \times (X \times X_1) , z \right\rangle_{H^s} = \dots = \left\langle R(T,t) \nabla \times (X \times X_6) , z \right\rangle_{H^s} = 0,
	\]
	which implies via \eqref{equation:DefHi} that
	\[
		\langle R(T, t) X, z \rangle_{H^s} = 0
	\]
	for all $z \in \operatorname{ker}(\mathcal{A}^*)$ and $X \in  \cup_{i=0}^{n} \mathcal{H}_i$.

	{\bfseries\itshape Conclusion.} It holds $\langle R(T, t) X, z \rangle_{H^s} = 0$ for all $z \in \operatorname{ker}(\mathcal{A}^*)$ and $X \in  \cup_{i=0}^{\infty} \mathcal{H}_i$. By taking $t = T$ in that statement, it follows that $\operatorname{ker}(\mathcal{A}^*) \perp  \cup_{i=0}^{\infty} \mathcal{H}_i$, so \Cref{proposition:uniondense} gives $z=0$ and the range of $\mathcal A$ is dense. Since $\mathcal{A}$ is bounded and $C^{\infty}_c((0,T);\mathbb{R})$ is dense in $L^2((0,T);\mathbb{R})$, the control $\widetilde{\alpha}$ can be chosen in $C^{\infty}_c((0,T);\mathbb{R})$ such that \eqref{equation:auxapproxcontrconstraint} holds.
\end{proof}

Let us recall that $\overline{y}$ is a fixed constant-in-space return method velocity provided by \Cref{theorem:convection} and that $\Phi^{v}$  defined via \eqref{equation:flow} denotes the flow of any suitable vector field $v$. For achieving a universal construction, in what follows we fix $T = 1$ and use in the definition of~$u^{\star}$ the observable family from \Cref{example:jumpprofiles}. The next lemma remains valid for $\overline y\equiv0$, which is the choice made for controls of the form \eqref{equation:nonlocalizedcontrol}.
\begin{lemma}\label{lemma:ytransportnonlocalized}
	Let $W$ be the solution to \eqref{equation:W_deg_c} with $T = 1$ for some $\widetilde{\alpha} \in L^2((0,1);\mathbb{R})$ and define
	\begin{equation}\label{equation:Psi}
			\Psi(t,x) \coloneq \Phi^{u^{\star}} (\Phi^{\overline{y}}(x;t,1); 1,t).
	\end{equation}
	Then, the solution to 
	\begin{equation*}
			\partial_t V + (\overline{y} \cdot \nabla) V  = - \widetilde{\alpha} \nabla \times \left( \sin(\Psi_1) \nabla \Psi_3\right), \quad
			V(0,\cdot) = 0
	\end{equation*}
	satisfies
	\[
	V(1) = W(1).
	\]
\end{lemma}
\begin{proof}
	Since $\overline{y}$ is spatially constant, its flow consists of translations and the method of characteristics provides
	\begin{equation}\label{equation:V_endpoint}
		\begin{aligned}
			V(1,x) & = - \int_0^1 \widetilde{\alpha}(t) \nabla \times \left( \sin(\Psi_1(t,z))\nabla \Psi_3(t,z) \right)|_{z = \Phi^{\overline{y}}(x;1,t)}  \, \mathrm d t \\
			& = - \int_0^1 \widetilde{\alpha}(t) \nabla \times ( \sin(\Psi_1(t,\Phi^{\overline{y}}(x;1,t)))\nabla \Psi_3(t,\Phi^{\overline{y}}(x;1,t)) ) \, \mathrm d t \\
			& = - \int_0^1 \widetilde{\alpha}(t) \nabla \times ( \sin(\Phi_1^{u^{\star}}(x;1,t))\nabla \Phi_3^{u^{\star}}(x;1,t) ) \, \mathrm d t 
		\end{aligned}
	\end{equation}
	Now, fix $t \in [0, 1]$ and let $s \in [t, 1]$. By a basic method of characteristics argument, both of the scalar functions 
	\begin{equation}\label{equation:AB_scalarfunctions}
		A(s,x) \coloneq \sin(\Phi_1^{u^{\star}}(x;s,t)), \quad B(s,x) \coloneq \Phi_3^{u^{\star}}(x; s, t)
	\end{equation}
	satisfy the homogeneous transport equations
	\[
		\partial_s A + u^{\star} \cdot \nabla A = 0, \quad  \partial_s B + u^{\star} \cdot \nabla B = 0.
	\]
	Differentiating the first transport equation in space gives
    \[
      \partial_s\nabla A+(u^\star\cdot\nabla)\nabla A
        =-(\nabla u^\star)^\top\nabla A,
    \]
    where $(\nabla u^\star)_{ij}=\partial_j u_i^\star$. The same holds for $B$. Moreover, for a $3\times3$ matrix $M$ and vectors $p,q \in \mathbb{R}^3$, one has the identity
    \[
      (M^\top p)\times q+p\times(M^\top q)
         =(\operatorname{tr}M)(p\times q)-M(p\times q)
    \]
    which we apply with $M=\nabla u^\star$, $p=\nabla A$, and $q=\nabla B$. Since $\operatorname{tr}\nabla u^\star= \nabla \cdot u^{\star} = 0$, it follows that 
	\begin{equation}\label{equation:def_w}
		w \coloneq - \nabla \times (A \nabla B)  = - \nabla A \times \nabla B
	\end{equation}
	satisfies the linearized ideal induction problem
	\[
		\begin{cases}
			\partial_s w + u^{\star} \cdot \nabla w - w \cdot \nabla u^{\star} = 0,\\
			w(t, x) = \cos(x_1)e_2,
		\end{cases}
	\]
	where the initial condition at time $t$ is determined from \eqref{equation:AB_scalarfunctions} and \eqref{equation:def_w} by using the identity $-\nabla \times (\sin(x_1)e_3) =  \cos(x_1)e_2$ for all $x \in \mathbb{T}^3$. Hence, by uniqueness of the solutions to \eqref{equation:its}, it follows that
	\[
		R(1,t) (\cos(x_1)e_2) = w(1, x) = - \nabla \times ( \sin(\Phi_1^{u^{\star}}(x;1,t))\nabla \Phi_3^{u^{\star}}(x;1,t) ),
	\]
	where $R(t, \tau)$ is the resolving operator for \eqref{equation:its} introduced in the proof of \Cref{proposition:finite-dim_control}. Plugging this into \eqref{equation:V_endpoint} yields
	\[
		V(1, x) = \int_0^1 R(1, t) (\widetilde{\alpha}(t) \cos(x_1) e_2) \, \mathrm d t = W(1, x)
	\]
	for all $x \in \mathbb{T}^3$.
\end{proof}

The next lemma demonstrates that the control from \Cref{lemma:ytransportnonlocalized} can be replaced by a divergence-free and zero mean force that is spatially supported in $\omega$. The idea of the proof is an MHD adaptation of that in \cite{NersesyanRissel25,NersesyanRissel2025B,Rissel26}, noting that one particular requirement here is the construction of a divergence-free control which is compatible with the magnetic field equation in the original nonlinear system; for this reason, the cutoff is applied below to the vector potential of the control.

\begin{lemma}\label{lemma:lineartransport_localizedcontrol}
	Let $m \in \mathbb{N}$, $\varepsilon > 0$, and $W_0, W_1 \in H^m_{\sigma}$.
	There exists $Q \in C^1_c((0,1); C^{\infty}_c(\omega; \mathbb{R}^3))\cap C^0([0,1]; L^2_{\sigma})$ such that the solution $W$ to the transport problem
	\begin{equation}\label{equation:lineartransport_controlled}
			\partial_t W + (\overline{y} \cdot \nabla) W = Q, \quad
			W(0, \cdot) = W_0
	\end{equation}
	satisfies 
	\[
		\|W(1,\cdot) - W_1\|_{H^m} < \varepsilon.
	\]
\end{lemma}
\begin{proof}
	Since the system \eqref{equation:lineartransport_controlled} is linear, and because the solution to the homogeneous problem with initial state $W_0$ equals $W_0$ at time $t = 1$ due to $\Phi^{\overline{y}}(x; 0, 1) = x$, it suffices to consider the initial state zero and the target state $W_1-W_0$. Let
	\[
		G \coloneq - \nabla \times \phi \in L^2((0,1); C^{\infty}(\mathbb{T}^3; \mathbb{R}^3)), \quad \phi \coloneq \widetilde{\alpha} \sin(\Psi_1) \nabla \Psi_3
	\]
	be the non-localized control obtained by applying \Cref{proposition:finite-dim_control} and \Cref{lemma:ytransportnonlocalized} for the target state $W_1-W_0$ and the present choice of $\varepsilon > 0$. By an approximation argument, we can assume without loss of generality that $\widetilde{\alpha} \in C^{\infty}_c((0,1);\mathbb{R})$ and thus that $\phi \in C^1_c((0,1); C^{\infty}(\mathbb{T}^3;\mathbb{R}^3))$. 
	
	As $\phi(r, \cdot)$ vanishes for $r$ close to the values $\{0,1\}$, the desired control $Q$ can now be defined for all $(t,x) \in [0,1]\times\mathbb{T}^3$ by means of
	\begin{equation}\label{equation:lQ}
		Q(t, x) \coloneq -\nabla \times \left[\chi(x) \sum_{k=1}^K \frac{\mathbb{I}_{[t_a^k, t_b^k]}(t)}{t_b^k-t_a^k} \phi\left( \frac{t-t_a^k}{t_b^k-t_a^k}, \Phi^{\overline{y}}\left(x; t, \frac{t-t_a^k}{t_b^k-t_a^k}\right) \right)\right],
	\end{equation}
	which is supported in $\omega$, divergence-free, and of zero mean. Let us recall that we fixed via \Cref{theorem:convection} the equidistant partition
	\begin{equation*}
		0 < t^0_c < t^1_a < t^1_b < t^1_c < t^2_a < t^2_b < t^2_c < \dots < t^K_a < t^K_b < t^K_c < 1
	\end{equation*}
	such that
	\begin{gather*}
		\overline{y}([0, t^0_c] \cup [t^K_c, 1]) = 0, \quad \Phi^{\overline{y}}(\mathcal{O}_i; 0, t) = \mathcal{O}, \\ \sum_{k=1}^K \chi\left( \Phi^{\overline{y}}\left(x; 0, r (t_b^k-t_a^k) + t_a^k \right)\right) = 1
	\end{gather*}
	for all $i \in \{1,\dots,K\}$, $t \in [t^i_a, t^i_b]$, $x \in \mathbb{T}^3$, and $r \in [0,1]$. Further recall from \Cref{theorem:convection} that $\Phi^{\overline{y}}(x; 0, 1) = x$ for all $x \in \mathbb{T}^3$. Therefore, it holds
	\begin{multline}\label{equation:chaloc}
		\int_0^1 Q(s, \Phi^{\overline{y}}(x; 1, s)) \, \mathrm d s \\
    \begin{aligned}
			& = \int_0^1 Q(s, \Phi^{\overline{y}}(x; 0, s)) \, \mathrm d s \\
			& = - \nabla \times \sum_{k=1}^K  \int_0^1 \frac{\mathbb{I}_{[t_a^k, t_b^k]}(s)}{t_b^k-t_a^k}  \chi(\Phi^{\overline{y}}(x; 0, s)) \phi\left(\frac{s-t_a^k}{t_b^k-t_a^k}, \Phi^{\overline{y}}\left(x; 0 , \frac{s-t_a^k}{t_b^k-t_a^k} \right)\right) \, \mathrm d s \\
			& = - \nabla \times \sum_{k=1}^K \int_0^1 \chi\left( \Phi^{\overline{y}}\left(x; 0, r (t_b^k-t_a^k) + t_a^k \right)\right) \phi(r, \Phi^{\overline{y}}(x; 0 , r)) \, \mathrm d r \\
			& = - \int_0^1 \nabla \times \left[\phi(r, \Phi^{\overline{y}}(x; 0, r))\right] \, \mathrm d r \\
			& = \int_0^1 G(r, \Phi^{\overline{y}}(x; 0, r)) \, \mathrm d r,
		\end{aligned}
	\end{multline}
	where we also used that $\overline{y}$ is spatially constant in order to calculate
	\[
		\nabla \times \left[\phi(r, \Phi^{\overline{y}}(x; 0, r))\right] = [\nabla \times \phi](r, \Phi^{\overline{y}}(x; 0, r))
	\]
	for all $x \in \mathbb{T}^3$ and $r \in [0,1]$. As a result of \eqref{equation:chaloc}, the solution to \eqref{equation:lineartransport_controlled} with $Q$ from \eqref{equation:lQ} satisfies
	\begin{equation*}
		\|W(1,\cdot) - W_1\|_{H^m}  = \left\|\int_0^1 G(r,\Phi^{\overline y}(\cdot;0,r))\, \mathrm d r-(W_1-W_0)\right\|_{H^m} < \varepsilon.
	\end{equation*}
\end{proof}

\begin{remark}\label{remark:strlincrtl}
	The proof of \Cref{lemma:lineartransport_localizedcontrol} provides through the construction in \eqref{equation:lQ} the universal control profile
	\[
		\psi(t, x) \coloneq \begin{cases}
			\widetilde{\psi}\left( \frac{t-t_a^k}{t_b^k-t_a^k}, \Phi^{\overline{y}}\left(x; t, \frac{t-t_a^k}{t_b^k-t_a^k}\right) \right), & \mbox{ if } t \in [t^k_a, t^k_b] \mbox{ for } k = 1, \dots, K,\\
			0, &  \mbox{ otherwise,}
		\end{cases}
	\]
	where $\widetilde{\psi} \coloneq \sin(\Psi_1) \nabla \Psi_3$ with $\Psi$ from \eqref{equation:Psi}. In particular, the function $\psi$ depends only on the universal choice of $u^{\star}$ and $\overline{y}$. The control obtained via \Cref{lemma:lineartransport_localizedcontrol} is then of the form
	\[
		Q(t, x) = \alpha_1(t)  \nabla \times (\chi(x) \psi(t,x)),
	\]
	where
	\[
		\alpha_1(t) \coloneq \begin{cases}
			- \frac{1}{(t_b^k-t_a^k)} \widetilde{\alpha}\left(\frac{t-t^k_a}{(t_b^k-t_a^k)}\right), & \mbox{ if } t \in [t^k_a, t^k_b] \mbox{ for } k = 1, \dots, K,\\
			0, &  \mbox{ otherwise,}
		\end{cases} 
	\]
	and $\widetilde{\alpha}$ is the parameter fixed in the proof of \Cref{lemma:lineartransport_localizedcontrol}. Concerning the case of a non-localized control, we may set $\overline y\equiv0$ in \eqref{equation:Psi} and take $\psi\coloneq\widetilde\psi$ and
	$\alpha_1 \coloneq - \widetilde{\alpha}$, hence $Q$ from the localized case is replaced by $Q(t, x) = \alpha_1(t) \nabla \times \psi(t,x)$. 
\end{remark}

\section{Controllability of the nonlinear MHD system}
The goal of this section is to establish two different nonlinear mechanisms, which are then combined in \Cref{subsection:conclusion} to conclude the proof of \Cref{theorem:main1}. The first is a return method type scaling limit for controlling the magnetic field in \Cref{subsection:control-magnetic}. The second uses well-prepared large initial data in \Cref{subsection:steeringthevelocitythroughwpm} to steer the velocity through the magnetic field. To unify the presentation, the convention $\omega = \mathbb{T}^3$ is used when referring to the  case \eqref{equation:nonlocalizedcontrol} of controls that are not spatially localized. 

\subsection{Well-posedness}
We begin by introducing the solution map associated with the incompressible MHD problem
\begin{equation}\label{equation:MHD_general}
	\begin{cases}
		\partial_t u - \nu \Delta u + u\cdot\nabla u  + \nabla p = b\cdot\nabla b + f, \\
		\partial_t b - \rho \Delta b + u \cdot \nabla b - b\cdot\nabla u  = g, \\
		\nabla \cdot u = \nabla \cdot b = 0, \\
		u(0,\cdot) = u_0, \,
		b(0,\cdot) = b_0,
	\end{cases}
\end{equation}
where $\nu, \rho \geq 0$. Whenever \eqref{equation:MHD_general} admits for any given $T > 0$, integer $k \geq 4$, divergence-free $u_0, b_0 \in H^k(\mathbb{T}^3; \mathbb{R}^3)$, and $f,g \in L^2_{\operatorname{loc}}(\mathbb{R}_+; H^{k}(\mathbb{T}^3;\mathbb{R}^3))$ with $\nabla \cdot g = 0$ a unique solution
\[
	(u,b) \in X_{k,T} \coloneq C([0,T];H^k(\mathbb{T}^3;\mathbb{R}^3) \times H^k(\mathbb{T}^3;\mathbb{R}^3)),
\]
we denote this solution by
\[	
	S(u_0, b_0, f, g) \coloneq S^{\nu,\rho}(u_0, b_0, f, g) \coloneq (u,b)
\]
and write
\[
	S_t(u_0, b_0, f, g) \coloneq S^{\nu, \rho}_t(u_0, b_0, f, g) \coloneq S(u_0, b_0, f, g)(t, \cdot) = (u,b)(t, \cdot)
\]
for all $t \in [0, T]$.

The following proposition gives standard local well-posedness for $3$D incompressible MHD with possibly zero viscosity and resistivity. See, for instance, \cite{JiangJuLi2010,Schmidt1988}, or \cite[Theorem 2.1]{Nersisyan2010} for $3$D incompressible Euler.
\begin{proposition}\label{proposition:localws}
	Let $k \geq 4$ be an integer, $\nu_0, \rho_0 > 0$, $(\nu,\rho)\in[0,\nu_0]\times[0,\rho_0]$, divergence-free $u_0, b_0 \in H^k(\mathbb{T}^3;\mathbb{R}^3)$, and forces $f, g \in L^2_{\operatorname{loc}}(\mathbb{R}_+; H^{k}(\mathbb{T}^3;\mathbb{R}^3))$ with $\nabla\cdot g=0$ be fixed. There is a maximal time $T^* = T^*(\nu, \rho, u_0, b_0, f, g) \in (0,\infty]$ such that for all $T \in  (0, T^*)$ the unique strong solution $(u,b) = (u^{\nu,\rho},b^{\nu,\rho}) \in X_{k,T}$ to \eqref{equation:MHD_general} exists and satisfies the following properties. 

	{\bfseries\itshape 1)} Given any $0 < T < T^*$, there are $\alpha_T, \beta_T > 0$ such that for all divergence-free $\widetilde{u}_0, \widetilde{b}_0 \in H^k(\mathbb{T}^3;\mathbb{R}^3)$ and $\widetilde{f}, \widetilde{g}\in L^2_{\operatorname{loc}}(\mathbb R_+;H^k(\mathbb{T}^3;\mathbb{R}^3))$ with $\nabla \cdot \widetilde{g} = 0$ and
		\begin{align*}
			D_0(\widetilde{u}_0, \widetilde{b}_0,\widetilde{f}, \widetilde{g}) & \coloneq \|(u_0, b_0) - (\widetilde{u}_0, \widetilde{b}_0)\|_{H^{k-1}(\mathbb{T}^3;\mathbb{R}^3) \times H^{k-1}(\mathbb{T}^3;\mathbb{R}^3)} \\
			& \quad + \|(f,g) - (\widetilde{f}, \widetilde{g})\|_{L^2([0,T]; H^{k-1}(\mathbb{T}^3;\mathbb{R}^3)\times H^{k-1}(\mathbb{T}^3;\mathbb{R}^3))} \\
			& < \alpha_T,
		\end{align*}
		the perturbed solution $S(\widetilde{u}_0, \widetilde{b}_0, \widetilde{f}, \widetilde{g})$ exists in $X_{k,T}$ and satisfies
		\begin{equation}\label{eq:local-mhd-stability}
			\|S(u_0, b_0, f, g) - S(\widetilde{u}_0, \widetilde{b}_0, \widetilde{f}, \widetilde{g})\|_{X_{k-1,T}} \leq \beta_T D_0(\widetilde{u}_0, \widetilde{b}_0,\widetilde{f}, \widetilde{g}) .
		\end{equation}
		
	{\bfseries\itshape 2)} One has the continuous Sobolev embedding $H^3(\mathbb{T}^3;\mathbb{R}^3) \hookrightarrow W^{1,\infty}(\mathbb{T}^3;\mathbb{R}^3)$ and the persistence of regularity estimate
		\begin{multline}\label{eq:local-mhd-persistence}
			\frac{\mathrm d}{\mathrm d t} \left(\| u(t, \cdot) \|_{H^k}^2 + \| b(t, \cdot) \|_{H^k}^2 \right)  \\
			\begin{aligned}
				& \leq C (1 +  \|u(t, \cdot)\|_{H^3} + \|b(t, \cdot)\|_{H^3} )\left(\| u(t, \cdot) \|_{H^k}^2 + \| b(t, \cdot) \|_{H^k}^2 \right) \\
				& \quad + \|f(t, \cdot)\|_{H^k}^2 + \|g(t, \cdot)\|_{H^k}^2,
			\end{aligned}
		\end{multline}
		where $C > 0$ is a generic constant depending on $k$.
		
	{\bfseries\itshape 3)} There exists a time $T^*_0 > 0$ such that the solutions $(u^{\nu,\rho},b^{\nu,\rho})$ exist and are uniformly bounded in $X_{k,T^*_0}$ with respect to $(\nu, \rho) \in  [0, \nu_0]\times [0,\rho_0]$. Moreover, the numbers $\alpha_T$ and $\beta_T$ can be chosen depending only on $k$, $T$, and an upper bound for the norm of the reference solution $(u,b)$ in $X_{k,T}$. 

	{\bfseries\itshape 4)} If $T^* < \infty$, then $\limsup_{ t \nearrow T^*} \left( \|u(t, \cdot) \|_{H^k}+\|b(t, \cdot)\|_{H^k}\right) = \infty$.
\end{proposition}

\subsection{Controlling the magnetic field}
\label{subsection:control-magnetic}

The following theorem relates controllability properties of the nonlinear system \eqref{equation:MHD} to those of linear problems governing the dynamics at the scale of the imposed data. This argument goes back to the return method approach from \cite{Coron95}. We also refer to \cite{FursikovImanuvilov1999, Nersesyan2021,CoronMarbachSueur2020,RisselWang2024,NersesyanRissel25,NersesyanRissel2025B} for some related situations; here the key point is to achieve approximation uniformly with respect to the diffusion parameters from bounded intervals that can contain zero.
\begin{theorem}\label{theorem:ctrlMag}
	Let $T>0$, $m\geq4$ be an integer, $\varepsilon>0$,
	$\nu_0 > 0$, $\rho_0>0$, $b_1\in H^m_\sigma$, and fix any bounded set
	$\mathcal{S} \subset H^m_\sigma$. Then, there exist
	$\delta_0\in(0,T)$ and $C>0$ such that, for every
	$\delta\in(0,\delta_0)$, one can choose controls $(\xi, \eta)$ of the form \eqref{equation:localizedcontrol} or \eqref{equation:nonlocalizedcontrol} with
	\[
		\xi \in C^\infty_c((0,\delta); C^\infty(\mathbb{T}^3;\mathbb{R})), \quad \eta \in C^1_c((0,\delta);C^\infty(\mathbb{T}^3;\mathbb{R}^3)) \cap C^0([0,\delta];L^2_\sigma),
	\]
	independently of $(u_0, b_0) \in \mathcal{S} \times \mathcal{S}$ and
	$(\nu,\rho)\in[0,\nu_0]\times[0,\rho_0]$
	such that the associated solution exists on $[0,\delta]$ in $X_{m,\delta}$ and satisfies
	\begin{equation}\label{equation:ctrlMag_c1}
		\|S_\delta^{\nu,\rho}(u_0,b_0,\xi e_3,\eta)	-(u_0,b_0+b_1)\|_{H^{m-1}\times H^{m-1}} < \varepsilon
	\end{equation}
	and
	\begin{equation}\label{equation:ctrlMag_c2}
		\|S_\delta^{\nu,\rho}(u_0, b_0, \xi e_3, \eta)\|_{H^m\times H^m} \leq C,
	\end{equation}
	with $C > 0$ independent of $\delta$, $\rho$, and $\nu$.
\end{theorem}

\begin{proof}
	In the case of controls of the form \eqref{equation:localizedcontrol}, let $\overline{y}$ be the vector field obtained via \Cref{theorem:convection}. For controls of the form \eqref{equation:nonlocalizedcontrol}, we take $\overline{y} \equiv 0$ throughout, including in the definition of $\Psi$ in \eqref{equation:Psi}; then, $\Phi^{\overline{y}}$ is the identity and no velocity control is used in \eqref{equation:defineub} below.
	Let $Q$ be a control obtained via \Cref{lemma:lineartransport_localizedcontrol} for the initial state $W_0 = 0$ and target $W_1 = b_1$ (or obtained via \Cref{remark:strlincrtl} when $\omega = \mathbb{T}^3$) so that the solution $W^0$ of \eqref{equation:lineartransport_controlled} with these data satisfies
	\[
		\| W^0(1, \cdot) - W_1\|_{H^{m-1}} < \varepsilon/2.
	\]
	This choice is independent of $(u_0, b_0) \in \mathcal{S} \times \mathcal{S}$ and
	$(\nu,\rho)\in[0,\nu_0]\times[0,\rho_0]$. Then, for $\delta > 0$ and arbitrary $(\nu,\rho)\in[0,\nu_0]\times[0,\rho_0]$ we denote by $(u, b)$ the solution to \eqref{equation:MHD_general} defined via
	\begin{equation}\label{equation:defineub}
		(u,b) \coloneq (u^{\nu,\rho,\delta},b^{\nu,\rho,\delta}) \coloneq S(u_0, b_0, \delta^{-2}\overline{y}'(\delta^{-1}\cdot), \delta^{-1}Q(\delta^{-1}\cdot,\cdot))   
	\end{equation}
	on its maximal existence interval $[0, T^*_{\delta})$, extending the forces by zero for $t > \delta$.  In view of \eqref{eq:pressure-localization}, the velocity $u$ does not change when the force $\delta^{-2}\overline{y}'(\delta^{-1}t)$ is replaced by $\xi e_3$ with $\xi(t,x)=\delta^{-2}\chi(x)\overline y_3'(\delta^{-1}t)(\int_{\mathbb T^3}\chi\, \mathrm d x)^{-1}$, which is of the form required in \eqref{equation:localizedcontrol}. Likewise, by \Cref{remark:strlincrtl}, the force $\delta^{-1}Q(\delta^{-1}t,\cdot)$ is of the form required for $\eta$ in \eqref{equation:localizedcontrol} or \eqref{equation:nonlocalizedcontrol} with $\alpha_2(t)=\delta^{-1}t$. In the following steps, we establish \eqref{equation:ctrlMag_c1} and \eqref{equation:ctrlMag_c2} and show that $T^*_{\delta}>\delta$ for $\delta > 0$ sufficiently small, uniformly with respect to $(u_0, b_0) \in \mathcal{S} \times \mathcal{S}$ and $(\nu,\rho)\in[0,\nu_0]\times[0,\rho_0]$.

	{\bfseries\itshape Step 1. Scaling ansatz and remainder equations. } For all $t \in [0, \min\{\delta, T^*_{\delta}\})$, we make the ansatz
	\begin{equation}\label{equation:ansatz}
		\begin{aligned}
			u(t, \cdot) &= \delta^{-1} \overline{y}(\delta^{-1}t) + U(\delta^{-1}t, \cdot) + r(t, \cdot),\\
			b(t, \cdot) &= W(\delta^{-1}t, \cdot) + q(t, \cdot),
		\end{aligned}
	\end{equation}
	where $r$ and $q$ are the remainders and the profiles $U$ and $W$ solve the transport equations
	\begin{equation}\label{equation:ctrlMgtrpprp}
		\begin{cases}
			\partial_t U + (\overline{y} \cdot \nabla) U = 0,\\
			U(0, \cdot) = u_0,
		\end{cases} \quad 	\begin{cases}
		\partial_t W + (\overline{y} \cdot \nabla) W = Q,\\
		W(0, \cdot) = b_0.
		\end{cases}
	\end{equation}
	Since the above problems are linear, and because one has $\Phi^{\overline{y}}(x; 0, 1) = x$ for all $x \in \mathbb{T}^3$ by \Cref{theorem:convection} (and trivially when $\overline{y} \equiv 0$), it follows that
	\begin{equation}\label{eq:ctrlMag-linear-final}
		U(1, \cdot) = u_0, \quad \|W(1, \cdot)-b_0-b_1\|_{H^{m-1}} < \varepsilon/2.
	\end{equation}
	The solution theory for the linear problems in \eqref{equation:ctrlMgtrpprp} and the choice of $(u_0, b_0) \in \mathcal{S} \times \mathcal{S}$ provide a bound
	\begin{equation}\label{equation:boundM}
		\sup\limits_{t \in [0,1]}\left(\|U(t)\|_{H^m} +  \|W(t)\|_{H^m}\right) \leq M,
	\end{equation}
	where $M > 1$ is independent of $(u_0, b_0) \in \mathcal{S} \times \mathcal{S}$ and $(\nu,\rho)\in[0,\nu_0]\times[0,\rho_0]$. Indeed, translations are isometries on $H^m$, so the left-hand side of \eqref{equation:boundM} is bounded by $\|u_0\|_{H^m}+\|b_0\|_{H^m}+\int_0^1\|Q(s)\|_{H^m}\, \mathrm d s$. Now, we plug~\eqref{equation:ansatz} into~\eqref{equation:MHD_general}, which yields that~$r(t, \cdot)$ and~$q(t, \cdot)$ satisfy for $t \in [0, \min \{ \delta, T^*_{\delta}\})$ the following equations:
	\begin{equation}\label{equation:remainder}
		\begin{cases}
			\partial_t r  - \nu \Delta r + ((\overline{y}_{\delta}  + U_{\delta}) \cdot \nabla) r + (r \cdot \nabla) U_{\delta} + (r \cdot \nabla) r + \nabla P = \Xi,\\
			\partial_t q - \rho \Delta q + ((\overline{y}_{\delta} + U_{\delta}) \cdot \nabla) q + (r \cdot \nabla) q = \Lambda,\\
			\nabla \cdot r = \nabla \cdot q = 0
		\end{cases}
	\end{equation}
	with initial conditions
	\begin{equation}\label{equation:remainderinitialstates}
		r(0, \cdot) = q(0, \cdot) = 0,
	\end{equation}
	and where
	\begin{align*}
		\Xi &\coloneq  \nu \Delta U_{\delta} - (U_{\delta} \cdot \nabla) U_{\delta} + (W_{\delta} \cdot \nabla)W_{\delta} + (q \cdot \nabla) W_{\delta} \\
		& \quad + (W_{\delta} \cdot \nabla) q + (q \cdot \nabla) q,\\
		\Lambda &\coloneq \rho \Delta W_{\delta} - (U_{\delta} \cdot \nabla) W_{\delta} - (r\cdot \nabla)W_{\delta} + (W_{\delta} \cdot \nabla) U_{\delta} \\
		& \quad + (q \cdot \nabla) U_{\delta} + (W_{\delta} \cdot \nabla)r + (q \cdot \nabla) r,\\
		U_{\delta}(t, \cdot) &\coloneq U(\delta^{-1}t,\cdot), \\
		W_{\delta}(t, \cdot) &\coloneq W(\delta^{-1}t, \cdot), \\
		\overline{y}_{\delta} &\coloneq \delta^{-1} \overline{y}(\delta^{-1}t).
	\end{align*}

	{\bfseries\itshape Step 2. Remainder estimates. } Let $t \in [0, \min \{ \delta, T^*_{\delta}\})$ and take the $H^{m-1}$-inner products of the equations in
	\eqref{equation:remainder} with $r$ and $q$, respectively. Using \eqref{equation:remainderinitialstates}
	and summing the resulting identities implies for $t \in [0, \min \{ \delta, T^*_{\delta}\})$ the energy inequality
	\begin{equation}\label{equation:restrq}
		E'(t) + cD(t) \leq CE(t) + CE^{3/2}(t) + C E^{1/2}(t) + C(\nu + \rho),
	\end{equation}
	where
	\begin{align*}
		E(t) & \coloneq \|r(t, \cdot)\|_{H^{m-1}}^2 + \|q(t, \cdot)\|_{H^{m-1}}^2,  \\ 
		D(t) & \coloneq \nu \|r(t, \cdot)\|_{H^m}^2 + \rho\|q(t, \cdot)\|_{H^m}^2
	\end{align*}
	and $c, C > 0$ are constants depending only on $m$ and the bound $M$ in \eqref{equation:boundM} and independent of $\delta > 0$, $(u_0, b_0) \in \mathcal{S} \times \mathcal{S}$, and $(\nu,\rho)\in[0,\nu_0]\times[0,\rho_0]$.
	To obtain \eqref{equation:restrq} above, we used that $H^{k}(\mathbb{T}^3;\mathbb{R})$ forms an algebra for $k > 3/2$, and thus
	\begin{align*}
		|\langle (u\cdot \nabla)v, v\rangle_{H^{m-1}}| & \lesssim \|u\|_{H^{m-1}}\|v\|_{H^{m-1}}^2, \\
		|\langle (u\cdot \nabla)w, v\rangle_{H^{m-1}}| & \lesssim \|u\|_{H^{m-1}}\|v\|_{H^{m-1}}\|w\|_{H^{m}}
	\end{align*}
	for $u,v \in H^{m-1}_{\sigma}$ and $w \in H^{m}_{\sigma}$. Further, we employed the standard commutator estimate
	\[
		\|\partial^\beta (a\cdot\nabla w) - a\cdot\nabla \partial^\beta w\|_{L^2} \lesssim \|\nabla a\|_{L^\infty}\|w\|_{H^m} +\|a\|_{H^m}\|\nabla w\|_{L^\infty},
	\]
	which holds for all multi-indices $|\beta|\leq m$ and vector fields $a, w \in H^{m}_{\sigma}$. Moreover, to avoid loss of regularity, we used cancellations due to integration by parts and the divergence-free constraint; in particular,
	\[
		| \langle (b \cdot \nabla)q, r \rangle_{H^{m-1}} + \langle (b \cdot \nabla)r, q \rangle_{H^{m-1}}| \lesssim \|b\|_{H^{m-1}} \|q\|_{H^{m-1}} \|r\|_{H^{m-1}},
	\]
	which implies via $b = W_{\delta} + q$ that
	\begin{align*}
		| \langle (b \cdot \nabla)q, r \rangle_{H^{m-1}} + \langle (b \cdot \nabla)r, q \rangle_{H^{m-1}}| & \lesssim (M + E(t)^{1/2})E(t) \\
		& = ME(t) + E(t)^{3/2}.
	\end{align*} The terms containing $\overline{y}_\delta$ do not contribute, as $\overline{y}_\delta$ is spatially constant. Moreover, for the terms $\nu\Delta U_\delta$ and $\rho\Delta W_\delta$ in $\Xi$ and $\Lambda$, integration by parts and Young's inequality give
	\begin{multline*}
	 \nu|\langle\Delta U_\delta,r\rangle_{H^{m-1}}|
	    +\rho|\langle\Delta W_\delta,q\rangle_{H^{m-1}}|\\
	 \le\tfrac\nu4\|\nabla r\|_{H^{m-1}}^2
	          +\tfrac\rho4\|\nabla q\|_{H^{m-1}}^2
	          +C(\nu+\rho)M^2,
	\end{multline*}
	where the first two terms on the right-hand side are absorbed by the dissipation. Here, we also used that $r$ and $q$ have zero mean, which follows by integrating \eqref{equation:MHD_general} and \eqref{equation:ctrlMgtrpprp} over $\mathbb{T}^3$, so that $D(t)$ is controlled via Poincar\'e's inequality by $\nu\|\nabla r\|_{H^{m-1}}^2+\rho\|\nabla q\|_{H^{m-1}}^2$.

	Since $E(0) = 0$ by \eqref{equation:remainderinitialstates}, it holds $E < 1$ until the first time $t^*_{\delta}$ at which $E=1$. If this time does not exist, we set $t^*_{\delta} = \infty$. Thus, for $t \in [0, \min \{ \delta, t^*_{\delta}, T^*_{\delta}\})$ it follows via Gr\"onwall's inequality that
	\begin{equation}\label{equation:energyrem}
		E(t) \leq C t \operatorname{e}^{Ct},
	\end{equation}
	uniformly over $(\nu,\rho) \in [0,\nu_0] \times  [0,\rho_0]$.

	{\bfseries\itshape Step 3. Continuation of $H^m$-regularity and conclusion.} Given any $\delta_0 \in (0, \min\{T,1\})$ such that $C\delta_0 \operatorname{e}^{C\delta_0} < 1/2$, we show that $T^{*}_{\delta} > \delta$ and that \eqref{equation:ctrlMag_c2} holds for all $\delta \in (0, \delta_0)$. To this end, we derive a higher order energy estimate for the perturbed state $(v, b)$, where we set $v \coloneq u - \overline{y}_{\delta}$. Substituting this into \eqref{equation:MHD_general}, and recalling that $\overline{y}$ is spatially constant, we obtain
	\begin{equation}\label{equation:psyst}
		\begin{cases}
			\partial_t v - \nu \Delta v + (v\cdot\nabla) v + (\overline{y}_\delta\cdot\nabla)v + \nabla p = (b\cdot\nabla) b,\\
			\partial_t b-\rho\Delta b + (v\cdot\nabla)b +(\overline{y}_\delta\cdot\nabla)b - (b \cdot\nabla) v = \delta^{-1} Q(\delta^{-1}t, \cdot),\\
			\nabla \cdot v= \nabla \cdot b = 0,\\
			(v(0,\cdot), b(0,\cdot)) = (u_0,b_0).
		\end{cases}
	\end{equation}
	Let $\beta$ be a multi-index with $|\beta|\leq m$.
	Applying $\partial^\beta$ to the equations in \eqref{equation:psyst}, taking
	the $L^2$-inner products with $\partial^\beta v$ and
	$\partial^\beta b$, respectively, and summing up implies
	\begin{multline*}
		\frac{1}{2} \frac{\mathrm d}{\mathrm d t}
		\left(
		\|\partial^\beta v\|_{L^2}^2
		+\|\partial^\beta b\|_{L^2}^2
		\right)
		+\nu\|\nabla\partial^\beta v\|_{L^2}^2
		+\rho\|\nabla\partial^\beta b\|_{L^2}^2\\
		\begin{aligned}
			& = -\langle\partial^\beta(v\cdot\nabla v), \partial^\beta v\rangle_{L^2} -\langle\partial^\beta(v\cdot\nabla b), \partial^\beta b\rangle_{L^2} \\
			& \quad + \langle\partial^\beta(b\cdot\nabla b), \partial^\beta v\rangle_{L^2} + \langle\partial^\beta(b\cdot\nabla v), \partial^\beta b\rangle_{L^2}\\
			& \quad - \langle\partial^\beta(\overline{y}_\delta \cdot \nabla v), \partial^\beta v\rangle_{L^2} -\langle\partial^\beta(\overline{y}_\delta \cdot \nabla b),\partial^\beta b\rangle_{L^2} \\
			& + \delta^{-1} \langle\partial^\beta Q(\delta^{-1}t,\cdot), \partial^\beta b\rangle_{L^2}.
		\end{aligned}
	\end{multline*}
	Above, the terms containing $\overline{y}_\delta$ vanish since
	\[
		\langle \partial^\beta(\overline{y}_\delta(t) \cdot\nabla z(t,\cdot)), \partial^\beta z(t,\cdot)\rangle_{L^2} = \frac{1}{2}\int_{\mathbb{T}^3} \overline{y}_\delta(t)\cdot\nabla |\partial^\beta z(t,x)|^2 \, \mathrm d x = 0
	\]
	for $z = v, b$. Summing over $|\beta| \leq m$ and applying integration by parts multiple times to cancel higher order transport terms, we obtain
	\begin{multline*}
		\frac{1}{2} \frac{\mathrm d}{\mathrm d t} \left(\|v(t, \cdot )\|_{H^m}^2 + \|b(t, \cdot )\|_{H^m}^2 \right) \\
		\begin{aligned}
			& \leq C \left( 	\|v(t, \cdot )\|_{W^{1,\infty}} +\|b(t, \cdot)\|_{W^{1,\infty}} \right) \left(\|v(t, \cdot )\|_{H^m}^2+\|b(t, \cdot )\|_{H^m}^2\right) \\ & \quad + \delta^{-1}\|Q(\delta^{-1}t,\cdot)\|_{H^m}\|b(t, \cdot )\|_{H^m}.
		\end{aligned}
	\end{multline*}
	On the bootstrap interval $[0, \min\{\delta,t^*_{\delta},T^*_{\delta}\})$, the continuous Sobolev embedding
	$H^{m-1}(\mathbb{T}^3) \hookrightarrow W^{1,\infty}(\mathbb{T}^3)$, which holds here by the assumption $m \geq 4$, yields
	\begin{multline*}
		\|v(t, \cdot )\|_{W^{1,\infty}} +\|b(t, \cdot)\|_{W^{1,\infty}} \\
		\begin{aligned}
			& \leq C \left(\|U_\delta(t, \cdot )\|_{H^{m-1}} + \|W_\delta(t, \cdot )\|_{H^{m-1}} + \|r(t, \cdot )\|_{H^{m-1}} + \|q(t, \cdot )\|_{H^{m-1}} \right)\\
			&\leq C + C\sqrt{2 E(t)}\\
			&\leq C,
		\end{aligned}
	\end{multline*}
	recalling from \eqref{equation:ansatz} and \eqref{equation:boundM} that
	\[
		v = U_\delta + r, \quad b = W_\delta + q, \quad \|U_\delta(t)\|_{H^m} + \|W_\delta(t)\|_{H^m}\leq M,
	\]
	and noting that the generic constant $C > 0$ is independent of $\delta \in (0, \delta_0)$, $(u_0, b_0) \in \mathcal{S} \times \mathcal{S}$ and $(\nu,\rho)\in[0,\nu_0]\times[0,\rho_0]$. Moreover, by Young's inequality
	\[
		2\delta^{-1}\|Q(\delta^{-1}t,\cdot)\|_{H^m}\|b\|_{H^m} \leq \delta^{-1}\|Q(\delta^{-1}t,\cdot)\|_{H^m}^2 +\delta^{-1}\|b\|_{H^m}^2,
	\]
	and thus it follows that
	\begin{multline}\label{eq:ctrlMag-hm-energy}
		\frac{\mathrm d}{\mathrm d t} \left(\|u(t, \cdot)-\overline{y}_\delta(t)\|_{H^m}^2 + \|b(t, \cdot)\|_{H^m}^2 \right) \\
		\leq (C+\delta^{-1}) \left(\|u(t, \cdot) - \overline{y}_\delta(t)\|_{H^m}^2+\|b(t, \cdot)\|_{H^m}^2	\right) + \delta^{-1}\|Q(\delta^{-1}t,\cdot)\|_{H^m}^2.
	\end{multline}
	By Gr\"onwall's inequality in \eqref{eq:ctrlMag-hm-energy}, using $\overline y_\delta(0)=0$, we obtain for $0\le t<\min\{\delta,t_\delta^*,T_\delta^*\}$
	\begin{multline}\label{eq:ctrlMag-hm-bound}
	 \|u(t)-\overline y_\delta(t)\|_{H^m}^2+\|b(t)\|_{H^m}^2\\
	 \le \operatorname{e}^{C\delta_0+1}
	   \left(\|u_0\|_{H^m}^2+\|b_0\|_{H^m}^2+
	            \int_0^1\|Q(s)\|_{H^m}^2\, \mathrm d s\right).
	\end{multline}
	Here, we used that $(C+\delta^{-1})t\le C\delta_0+1$ and the substitution $s=\delta^{-1}t$. This bound is uniform with respect to $(u_0, b_0) \in \mathcal{S} \times \mathcal{S}$ and $(\nu,\rho)\in[0,\nu_0]\times[0,\rho_0]$. Moreover, if $t^*_{\delta}\le\delta$ and $t^*_{\delta}<T^*_{\delta}$, then \eqref{equation:energyrem} would imply $1=E(t^*_{\delta})\le C\delta_0\operatorname{e}^{C\delta_0}<1/2$, which is a contradiction. Hence, \eqref{eq:ctrlMag-hm-bound} holds on $[0,\min\{\delta,T^*_{\delta}\})$, and part~4 of \Cref{proposition:localws} yields $T^*_\delta > \delta$. Since $\overline{y}_{\delta}(\delta) = 0$, the estimate \eqref{equation:ctrlMag_c2} follows from \eqref{eq:ctrlMag-hm-bound}. Finally, by \eqref{equation:ansatz}, \eqref{eq:ctrlMag-linear-final}, and \eqref{equation:energyrem}, we have
	\begin{align*}
	 \|(u(\delta),b(\delta))-(u_0,b_0+b_1)\|_{H^{m-1}\times H^{m-1}}
	   &\le \sqrt{E(\delta)}+\|W(1)-b_0-b_1\|_{H^{m-1}}\\
	   &<\sqrt{C\delta \operatorname{e}^{C\delta}}+\varepsilon/2,
	\end{align*}
	and \eqref{equation:ctrlMag_c1} follows after reducing $\delta_0$ such that $C\delta_0 \operatorname{e}^{C\delta_0}<\varepsilon^2/4$.
\end{proof}

\subsection{Steering the velocity through the magnetic field}\label{subsection:steeringthevelocitythroughwpm}

Starting from any initial velocity $u_0$ and a large initial magnetic field of the form $b_0 + \delta^{-1/2}\kappa$ with divergence-free $\kappa$, one can show that the velocity at time $t = \delta$ approximates in the limit $\delta \longrightarrow 0$ the state
\[
	u_0 + \mathbb{P}[(\kappa \cdot \nabla)\kappa],
\]
where $\mathbb{P}$ denotes the Leray projection operator $H^k(\mathbb{T}^3;\mathbb{R}^3) \longrightarrow H^k_{\sigma}$ for $k \geq 0$. Thus, as explained later in \Cref{subsection:conclusion}, the MHD dynamics can approximately reach all velocity states of the form
\[
	u_0 + \sum_{i=1}^N \mathbb{P}[(\kappa_i \cdot \nabla)\kappa_i]
\]
for some $N \in \mathbb{N}$.

\begin{theorem}\label{therore:lcsMagVel}
    Let~$m \geq 4$ be an integer, $\nu_0 > 0$, $\rho_0 > 0$, $\kappa \in C^{\infty}_{\sigma}$, and $(u_0, b_0) \in H^{m}_{\sigma} \times H^{m}_{\sigma}$. Then, for all sufficiently small $\delta > 0$, the solution $S^{\nu, \rho}(u_0, b_0 + \delta^{-1/2}\kappa, 0, 0)$ exists on $[0,\delta]$ and, as $\delta \longrightarrow 0$, one has the convergence
	\begin{align}\label{equation:limitlcst}
		S^{\nu, \rho}_{\delta}(u_0, b_0 + \delta^{-1/2}\kappa, 0, 0) - (0,\delta^{-1/2}\kappa) \longrightarrow (u_0 + \mathbb{P}[(\kappa \cdot \nabla)\kappa], b_0)
	\end{align}
	in the $H^{m-1}\times H^{m-1}$-norm, and the limit is uniform over all $(u_0, b_0)$ from a fixed ball in $H^{m}_{\sigma}\times H^{m}_{\sigma}$ and all $(\nu,\rho) \in [0,\nu_0]\times[0,\rho_0]$. Moreover,
	\begin{equation}\label{equation:lcsMagVel_c2}
		\|S^{\nu, \rho}_{\delta}(u_0, b_0 + \delta^{-1/2}\kappa, 0, 0)- (0,\delta^{-1/2}\kappa)\|_{H^m\times H^m} \leq C,
	\end{equation}
	with $C > 0$ independent of $\delta$, $\rho$, $\nu$, and of $(u_0, b_0)$ from a fixed ball in $H^{m}_{\sigma}\times H^{m}_{\sigma}$.
\end{theorem}
\begin{proof}
	We consider for $\delta \in (0, 1)$ the perturbed MHD trajectory $(U_{\delta}, Z_{\delta})$ defined via
	\begin{equation}\label{equation:UZ}
		(U_{\delta}, Z_{\delta}) \coloneq (U_{\delta}^{\nu, \rho}, Z_{\delta}^{\nu,\rho}) \coloneq S^{\nu, \rho}(u_0, b_0 + \delta^{-1/2}\kappa, 0, 0) - (0,\delta^{-1/2}\kappa)
	\end{equation}
	and denote by $T_{\delta}^*> 0$ the maximal existence time such that $U_{\delta}$ and $Z_{\delta}$ are $H^{m}$-regular on $[0,T_{\delta}^*)$ and satisfy in $\mathbb{T}^3\times[0,T_{\delta}^*)$ the equations
	\begin{align*}
		\partial_t U_{\delta} - \nu \Delta U_{\delta} + (U_{\delta} \cdot \nabla)U_{\delta} + \nabla P_{\delta} = \left((Z_{\delta} + \delta^{-1/2} \kappa)\cdot \nabla\right)(Z_{\delta} + \delta^{-1/2} \kappa)
	\end{align*}
	and
	\begin{multline*}
		\partial_t Z_{\delta} - \rho \Delta (Z_{\delta}+\delta^{-1/2}\kappa) + (U_{\delta} \cdot \nabla)(Z_{\delta}+\delta^{-1/2}\kappa)  \\ 
		= \left((Z_{\delta}+\delta^{-1/2}\kappa)  \cdot \nabla\right)U_{\delta},
	\end{multline*}
	together with the initial conditions
	\[
		(U_{\delta}, Z_{\delta})(0, \cdot) = (u_0, b_0).
	\]
	If $T_{\delta}^* < \infty$, then the $H^{m}$-norms of $U_{\delta}$ and $Z_{\delta}$ blow up at time $T_{\delta}^*$. We first bound $(U_\delta,Z_\delta)$ in $H^m\times H^m$ on $[0,\delta]$. Let $\beta$ be a multi-index with $|\beta|\le m$. Applying $\partial^\beta$ to the above equations for $U_\delta$ and $Z_\delta$, taking the $L^2$-inner products with $\partial^\beta U_\delta$ and $\partial^\beta Z_\delta$, respectively, and adding the results, we obtain
	\begin{multline}\label{eq:UZ-energy-identity}
		\frac{1}{2}\frac{\mathrm d}{\mathrm d t}\left(\|\partial^\beta U_\delta\|_{L^2}^2+\|\partial^\beta Z_\delta\|_{L^2}^2\right)+\nu\|\nabla\partial^\beta U_\delta\|_{L^2}^2+\rho\|\nabla\partial^\beta Z_\delta\|_{L^2}^2\\
		\begin{aligned}
			& =I_\beta+\delta^{-1}\langle\partial^\beta((\kappa\cdot\nabla)\kappa),\partial^\beta U_\delta\rangle_{L^2}+\delta^{-1/2}\rho\langle\partial^\beta\Delta\kappa,\partial^\beta Z_\delta\rangle_{L^2}\\
			& \quad+\delta^{-1/2}\langle\partial^\beta((\kappa\cdot\nabla)Z_\delta+(Z_\delta\cdot\nabla)\kappa),\partial^\beta U_\delta\rangle_{L^2}\\
			& \quad+\delta^{-1/2}\langle\partial^\beta((\kappa\cdot\nabla)U_\delta-(U_\delta\cdot\nabla)\kappa),\partial^\beta Z_\delta\rangle_{L^2},
		\end{aligned}
	\end{multline}
	where $I_\beta$ collects the terms that are quadratic in $(U_\delta,Z_\delta)$, that is,
	\begin{align*}
		I_\beta & \coloneq -\langle\partial^\beta(U_\delta\cdot\nabla U_\delta), \partial^\beta U_\delta\rangle_{L^2} -\langle\partial^\beta(U_\delta\cdot\nabla Z_\delta), \partial^\beta Z_\delta\rangle_{L^2} \\
		& \quad + \langle\partial^\beta(Z_\delta\cdot\nabla Z_\delta), \partial^\beta U_\delta\rangle_{L^2} + \langle\partial^\beta(Z_\delta\cdot\nabla U_\delta), \partial^\beta Z_\delta\rangle_{L^2}.
	\end{align*}
	These terms are treated as in the proof of \Cref{theorem:ctrlMag}. Moreover, since $\nabla\cdot\kappa=0$, we have
	\begin{equation}\label{eq:UZ-kappa-cancellation}
		\langle(\kappa\cdot\nabla)\partial^\beta Z_\delta,\partial^\beta U_\delta\rangle_{L^2}+\langle(\kappa\cdot\nabla)\partial^\beta U_\delta,\partial^\beta Z_\delta\rangle_{L^2}=0,
	\end{equation}
	so that the last two lines of \eqref{eq:UZ-energy-identity} contain no derivatives of $(U_\delta,Z_\delta)$ of order $m+1$. Let
	\[
		Y_\delta(t)\coloneq\left(1+\|U_\delta(t,\cdot)\|_{H^m}^2+\|Z_\delta(t,\cdot)\|_{H^m}^2\right)^{1/2}.
	\]
	Summing \eqref{eq:UZ-energy-identity} over $|\beta|\le m$, and using \eqref{eq:UZ-kappa-cancellation}, the commutator estimate, and the embedding $H^{m-1}(\mathbb{T}^3)\hookrightarrow W^{1,\infty}(\mathbb{T}^3)$, we get
	\[
		Y_\delta Y_\delta'\leq C_mY_\delta^3+C_\kappa\delta^{-1/2} Y_\delta^2 + C_\kappa \delta^{-1}Y_\delta
	\]
	on $[0,T^*_\delta)$, where $C_{\kappa}>0$ depends only on $m$, $\kappa$, and $\rho_0$. Dividing this by $Y_{\delta} \geq 1$ and passing to the scaling $s = t / \delta$, it follows for $0 \leq s < \min\{1, T_{\delta}^*/ \delta \}$ that
	\begin{equation}\label{eq:UZ-rescaled-energy}
		\frac{\mathrm d}{\mathrm d s}Y_{\delta}(\delta s) \leq C_\kappa +C_\kappa\sqrt\delta Y_{\delta}(\delta s) + C_m \delta Y_{\delta}(\delta s)^2.
	\end{equation}
	We choose $R>0$ such that $(1+\|u_0\|_{H^m}^2+\|b_0\|_{H^m}^2)^{1/2}\le R$ for all $(u_0,b_0)$ from the fixed ball, and take $\delta$ so small that
	\[
		2 C_\kappa\sqrt\delta\,(R+C_\kappa+1)+4 C_m\delta(R+C_\kappa+1)^2\le1.
	\]
	As long as $Y_\delta(\delta s)\le2(R+C_\kappa+1)$, the two terms on the right-hand side of \eqref{eq:UZ-rescaled-energy} containing $\sqrt\delta$ and $\delta$ sum to at most one. Integrating \eqref{eq:UZ-rescaled-energy} from $0$ to $s\le1$ then yields $Y_\delta(\delta s)\le R+s(C_\kappa+1)\le R+C_\kappa+1$. Since this bound is strictly smaller than $2(R+C_\kappa+1)$, a continuity argument shows that it holds for all $0\le s<\min\{1,T_\delta^*/\delta\}$. If $T_\delta^*\le\delta$, then $(U_\delta,Z_\delta)$ would stay bounded in $H^m\times H^m$ up to $T_\delta^*$, contradicting part~4 of \Cref{proposition:localws}, since $\delta^{-1/2}\kappa$ is fixed for this $\delta$. Thus, $T_\delta^*>\delta$ and
	\begin{equation}\label{eq:UZ-uniform-bound}
		\sup_{0\le t\le\delta}Y_\delta(t)\le R+C_\kappa+1.
	\end{equation}
	Taking $t=\delta$ in \eqref{eq:UZ-uniform-bound} proves \eqref{equation:lcsMagVel_c2}. Now, we make for the limit $\delta \longrightarrow 0$ the ansatz
	\begin{equation}\label{equation:UZansatz}
		\begin{aligned}
			U_{\delta}(t, \cdot) & = u_0 + \delta^{-1} t \mathbb{P}[(\kappa \cdot \nabla)\kappa] + \widetilde{R}_{\delta}(t, \cdot), \\
			Z_{\delta}(t, \cdot) & = b_0 + \delta^{-1/2} t\rho \Delta \kappa + \widehat{R}_{\delta}(t, \cdot),
		\end{aligned}
	\end{equation}
	noting that $\widetilde{R}_{\delta}(0, \cdot) = \widehat{R}_{\delta}(0, \cdot) = 0$ and that the gradient part of $(\kappa\cdot\nabla)\kappa$ can be absorbed by the pressure.
	
	The assertion \eqref{equation:limitlcst} follows therefore via \eqref{equation:UZ}, if we can establish in the limit $\delta \longrightarrow 0$ the remainder estimates
	\begin{equation}\label{equation:limitRdelta}
		\|\widetilde{R}_{\delta}(\delta, \cdot)\|_{H^{m-1}} + \|\widehat{R}_{\delta}(\delta, \cdot)\|_{H^{m-1}} \longrightarrow 0,
	\end{equation}
	uniformly over all $(u_0, b_0)$ from a fixed ball in $H^{m}_{\sigma}\times H^{m}_{\sigma}$ and all $(\nu,\rho) \in [0,\nu_0]\times[0,\rho_0]$. To establish \eqref{equation:limitRdelta}, we begin by noting that  for each $\delta>0$ the remainders $\widetilde{R}_{\delta}$ and $\widehat{R}_{\delta}$ satisfy in $[0, T_{\delta}^*) \times \mathbb{T}^3$ the equations
	\begin{equation}\label{equation:remeqlcst1}
		\begin{multlined}
			\partial_t \widetilde{R}_{\delta} - \nu \Delta  \widetilde{R}_{\delta}  +  \widetilde{R}_{\delta} \cdot \nabla \widetilde{R}_{\delta} + \nabla \widetilde{P} =  \nu \Delta (U_{\delta} - \widetilde{R}_{\delta}) + \delta^{-1/2} (Z_{\delta} - \widehat{R}_{\delta}) \cdot \nabla \kappa \\
			\begin{aligned}
				& +  \delta^{-1/2} \widehat{R}_{\delta} \cdot \nabla \kappa - (U_{\delta} - \widetilde{R}_{\delta}) \cdot \nabla (U_{\delta} - \widetilde{R}_{\delta}) - (U_{\delta} - \widetilde{R}_{\delta}) \cdot \nabla \widetilde{R}_{\delta} \\
				& - \widetilde{R}_{\delta}  \cdot \nabla (U_{\delta} - \widetilde{R}_{\delta})+ (Z_{\delta} - \widehat{R}_{\delta}) \cdot \nabla (Z_{\delta} - \widehat{R}_{\delta}) + (Z_{\delta} - \widehat{R}_{\delta}) \cdot \nabla \widehat{R}_{\delta} \\
				& + \widehat{R}_{\delta} \cdot \nabla (Z_{\delta} - \widehat{R}_{\delta}) + \delta^{-1/2} \kappa \cdot \nabla (Z_{\delta} - \widehat{R}_{\delta}) + \widehat{R}_{\delta} \cdot \nabla \widehat{R}_{\delta} + \delta^{-1/2} \kappa \cdot \nabla \widehat{R}_{\delta}
			\end{aligned}
		\end{multlined}
	\end{equation}
	and
	\begin{equation}\label{equation:remeqlcst2}
		\begin{multlined}
			\partial_t\widehat{R}_{\delta}  - \rho \Delta \widehat{R}_{\delta} = \rho \Delta (Z_{\delta} - \widehat{R}_{\delta}) - \delta^{-1/2} (U_{\delta} - \widetilde{R}_{\delta}) \cdot \nabla \kappa  - \delta^{-1/2}  \widetilde{R}_{\delta} \cdot \nabla \kappa \\
			\begin{aligned}
				& - (U_{\delta} - \widetilde{R}_{\delta}) \cdot  \nabla (Z_{\delta} - \widehat{R}_{\delta}) - (U_{\delta} - \widetilde{R}_{\delta}) \cdot \nabla \widehat{R}_{\delta} - \widetilde{R}_{\delta} \cdot \nabla (Z_{\delta} - \widehat{R}_{\delta})  \\
				& - \widetilde{R}_{\delta} \cdot \nabla \widehat{R}_{\delta}  + (Z_{\delta} - \widehat{R}_{\delta}) \cdot \nabla (U_{\delta} - \widetilde{R}_{\delta}) + (Z_{\delta} - \widehat{R}_{\delta}) \cdot \nabla \widetilde{R}_{\delta} \\
				& + \widehat{R}_{\delta}  \cdot \nabla (U_{\delta} - \widetilde{R}_{\delta}) + \widehat{R}_{\delta} \cdot \nabla \widetilde{R}_{\delta} + \delta^{-1/2} \kappa \cdot \nabla (U_{\delta} - \widetilde{R}_{\delta}) + \delta^{-1/2} \kappa \cdot \nabla \widetilde{R}_{\delta}
			\end{aligned}
		\end{multlined}
	\end{equation}
	where
	\[
		U_{\delta} - \widetilde{R}_{\delta} = u_0 + \delta^{-1} t \mathbb{P}[(\kappa \cdot \nabla)\kappa], \quad Z_{\delta} - \widehat{R}_{\delta} = b_0 + \delta^{-1/2} t\rho \Delta \kappa.
	\]
	In view of \eqref{equation:UZansatz}, note that there exists a constant $C > 0$ such that for all $\delta \in (0,1]$ and $t \in [0, \min\{\delta, T^*_{\delta}\})$, it holds
	\[
		\|U_\delta(t, \cdot )-\widetilde{R}_\delta(t, \cdot )\|_{H^m} + \|Z_\delta(t, \cdot)-\widehat{R}_\delta(t, \cdot)\|_{H^m} \leq C.
	\]
	
	Similarly to the proof of \Cref{theorem:ctrlMag}, we consider for $t \in [0,T_{\delta}^*)$ the remainder energy
	\[
		E_{\delta}(t) \coloneq \| \widetilde{R}_{\delta}\|_{H^{m-1}}^2 + \| \widehat{R}_{\delta}\|_{H^{m-1}}^2,
	\]
	which satisfies $E_{\delta}(0) = 0$ by construction. Taking the $H^{m-1}(\mathbb{T}^3;\mathbb{R}^3)$ inner products of the equations \eqref{equation:remeqlcst1} and \eqref{equation:remeqlcst2} with $\widetilde{R}_{\delta}$ and $\widehat{R}_{\delta}$, respectively, and adding the resulting expressions, yields for $t \in [0,\min\{\delta, T^*_{\delta}\})$ the estimate
	\begin{equation}\label{eq:lcsMagVel-remainder-energy}
	\begin{aligned}
		E_{\delta}'(t) & \leq C(1+\delta^{-1/2})E_{\delta}(t) +CE_{\delta}(t)^{3/2} \\
		& \quad + C (1+\delta^{-1/2}) E_{\delta}(t)^{1/2} + C(\nu + \rho).
	\end{aligned}
	\end{equation}
    To obtain \eqref{eq:lcsMagVel-remainder-energy}, we used that the highest order terms containing $\delta^{-1/2} (\kappa \cdot \nabla)$ cancel when adding the terms coming from both equations \eqref{equation:remeqlcst1} and \eqref{equation:remeqlcst2}, as in \eqref{eq:UZ-kappa-cancellation}. The remaining terms are estimated as in the proof of \Cref{theorem:ctrlMag}, uniformly over all $(u_0, b_0)$ from a fixed ball in $H^{m}_{\sigma}\times H^{m}_{\sigma}$ and over all $(\nu,\rho) \in [0,\nu_0]\times[0,\rho_0]$. In particular, the terms $\nu \Delta (U_{\delta} - \widetilde{R}_{\delta})$ and $\rho \Delta (Z_{\delta} - \widehat{R}_{\delta})$ are treated via integration by parts and Young's inequality as in the proof of \Cref{theorem:ctrlMag}, which leads to the term $C(\nu+\rho)$. By \eqref{eq:UZ-uniform-bound} and \eqref{equation:UZansatz}, we have $E_\delta(t)\leq C$ for $t \in [0,\delta]$, and Young's inequality implies $\delta^{-1/2}E_\delta^{1/2}\leq(1+\delta^{-1}E_\delta)/2$. Therefore, \eqref{eq:lcsMagVel-remainder-energy} yields $E_\delta'\leq C(1+\delta^{-1})E_\delta+C$ and, since $E_\delta(0)=0$, Gr\"onwall's inequality provides $E_\delta(t)\le Ct\operatorname{e}^{C(1+\delta^{-1})t}\le C\delta\operatorname{e}^{2C}$ for $0\le t\le\delta\le1$. This shows \eqref{equation:limitRdelta}. Moreover, as the term $\delta^{-1/2} t\rho \Delta \kappa$ in \eqref{equation:UZansatz} equals $\rho\sqrt\delta\,\Delta\kappa$ at $t=\delta$, we obtain
    \begin{multline}\label{eq:lcsMagVel-final}
      \|U_\delta(\delta)-u_0-\mathbb P[(\kappa\cdot\nabla)\kappa]\|_{H^{m-1}}
                 +\|Z_\delta(\delta)-b_0\|_{H^{m-1}}\\
      \le\sqrt{2E_\delta(\delta)}+\rho_0\sqrt\delta\,\|\Delta\kappa\|_{H^{m-1}}
                 \le C\sqrt\delta,
    \end{multline}
    where $C > 0$ depends only on $m$, $\kappa$, $\nu_0$, $\rho_0$, and the radius of the ball containing $(u_0,b_0)$. The assertion \eqref{equation:limitlcst} now follows from \eqref{equation:UZ} and \eqref{eq:lcsMagVel-final}.
\end{proof}

\subsection{Conclusion}\label{subsection:conclusion}

\begin{figure}[htbp]
\centering
\begin{tikzpicture}[x=1pt,y=1pt,font=\footnotesize,
  every node/.style={inner sep=1pt,align=center},
  line join=round,line width=.45pt]
  \node at (52,46) {Steer close to rest};
  \node at (167,46) {Wait near rest};
  \node at (284,46) {Steer close to the target};
  \draw (0,0) rectangle (336,22);
  \fill[FigureInk!16] (77,.25) rectangle (103.75,21.75);
  \fill[FigureInk!16] (309,.25) rectangle (335.75,21.75);
  \foreach \x in {77,104,232,309}{\draw (\x,0)--(\x,22);}
  \node at (38.5,11) {Steer $u$};
  \node at (90.5,11) {$-B_0$};
  \node at (168,11) {Controls off, $\xi=\eta=0$};
  \node at (270.5,11) {Steer $u$};
  \node at (322.5,11) {$B_1$};
  \foreach \x/\whentime in {0/0,104/\tau_1,232/{T-\tau_2},336/T}{
    \draw (\x,22)--(\x,26);
    \node[above] at (\x,26) {$\whentime$};
  }
  \draw (270.5,0)--(270.5,-11)--(168,-11)--(168,-22);
  \node[fill=white] at (168,-23) {One velocity increment};
  \draw (8,-60) rectangle (328,-33);
  \fill[FigureInk!16] (8.25,-59.75) rectangle (125,-33.25);
  \fill[FigureInk!16] (211,-59.75) rectangle (327.75,-33.25);
  \draw (125,-60)--(125,-33) (211,-60)--(211,-33);
  \node at (66.5,-46.5) {Add to $B$\\$h^{-1/2}\sqrt{a_l}\,\kappa_l$};
  \node at (168,-46.5) {Controls off\\for time $h$};
  \node at (269.5,-46.5) {Subtract from $B$\\$h^{-1/2}\sqrt{a_l}\,\kappa_l$};
\end{tikzpicture}
\caption{The control strategy in the proof of \Cref{theorem:main1}. Gray boxes indicate time intervals on which \Cref{theorem:ctrlMag} is applied; at the end of the first and of the last stage, it is used to add $-B_0$ and $B_1$ to the magnetic field, respectively. Bottom: the three time intervals used for changing the velocity approximately by $a_l\mathbb P[(\kappa_l\cdot\nabla)\kappa_l]$, while the magnetic field is at the end approximately the same as at the beginning.}
\label{figure:strategy}
\end{figure}
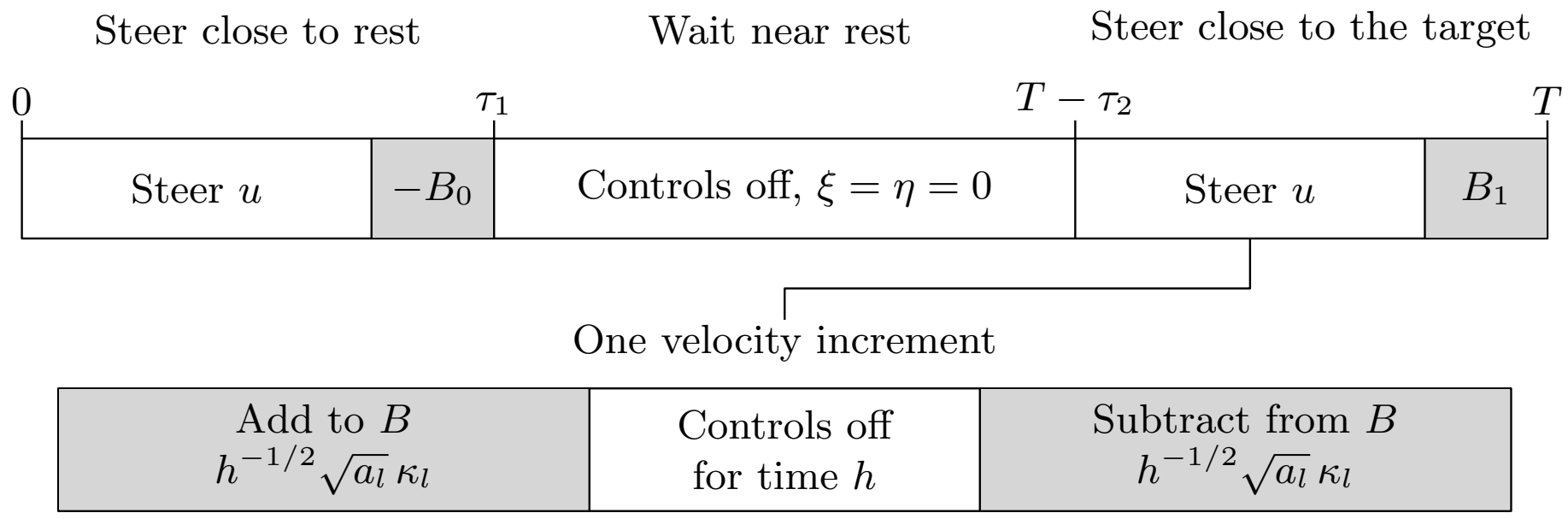

We now prove \Cref{theorem:main1} by a strategy that consists of three main stages: first, we steer the system close to rest, then wait with controls switched off until the control time is almost reached, and finally drive the system close to the target state. In this process, intermediate auxiliary targets are approximated in $H^3_{\sigma}\times H^3_{\sigma}$ by solutions with values in $H^4(\mathbb{T}^3;\mathbb{R}^3)\times H^4(\mathbb{T}^3;\mathbb{R}^3)$, using only controls that are independent of $(\nu, \rho) \in [0, \nu_0] \times[0, \rho_0]$. This strategy is illustrated in \Cref{figure:strategy}.

\begin{proof}[Proof of \Cref{theorem:main1}]
{\bfseries\itshape Step 1.} By a density argument, we can assume without loss of generality that the target states $u_1$ and $B_1$ fixed in \Cref{theorem:main1} are smooth; more precisely, we replace $(u_1, B_1)$ by an element of $C^{\infty}_{\sigma} \times C^{\infty}_{\sigma}$ at the cost of an error of at most $\varepsilon/4$ in \eqref{equation:controllabilityconstraint}. In what follows, the distance between two states $(u,b)$ and $(u',b')$ is measured by $\|u-u'\|_{H^3}+\|b-b'\|_{H^3}$, which is equivalent to the norm of $H^3\times H^3$ used so far.

{\bfseries\itshape Step 2.}  We first construct the final steering stage, allowing us to choose the parameters on which chronologically earlier control stages will depend. To this end, we approximate the target $u_1$ via \Cref{proposition:closspan} by
\begin{equation}\label{equation:repwidetildeu1}
	\widetilde{u}_1 \coloneq \sum_{l=1}^M a_l \mathbb{P}[(\kappa_l \cdot \nabla)\kappa_l]
\end{equation}
such that
\[
	\|u_1 - \widetilde{u}_1\|_{H^3} < \varepsilon/4
\]
for some $M \in \mathbb{N}$, $\kappa_1, \dots, \kappa_M \in C^{\infty}_{\sigma}$ and $a_1, \dots, a_M > 0$ that are independent of $(\nu, \rho) \in [0, \nu_0] \times[0, \rho_0]$. 

Then, we combine Theorems~\ref{theorem:ctrlMag} and~\ref{therore:lcsMagVel} to obtain controls $\widehat{\xi}$ and $\widehat{\eta}$ that steer the system \eqref{equation:MHD} (with forces $\xi = \widehat{\xi}$ and $\eta = \widehat{\eta}$) from $(0,0)$ to the $\varepsilon/8$-neighborhood of $(\widetilde{u}_1, B_1)$ in $H^3\times H^3$ during a possibly short time $\tau_2 \in (0, T/3)$. In this process, for each velocity increment $a_l \mathbb{P}[(\kappa_l \cdot \nabla)\kappa_l]$ in \eqref{equation:repwidetildeu1}, we first fix via \Cref{therore:lcsMagVel} the duration of the unforced evolution, and then prepare the magnetic field via \Cref{theorem:ctrlMag} sufficiently accurately for the uniform stability estimate in \Cref{proposition:localws}; the large magnetic increment added when applying \Cref{therore:lcsMagVel} is subsequently removed by using again \Cref{theorem:ctrlMag}.

Let us describe this procedure in more detail. Assume that the current state $(u,b)$ belongs to a bounded subset of $H^4_\sigma\times H^4_\sigma$ which is independent of $(\nu,\rho)$. By \eqref{eq:lcsMagVel-final}, applied with $\sqrt{a_l}\kappa_l$ in place of $\kappa$, the solution $S(u,b+h^{-1/2}\sqrt{a_l}\kappa_l,0,0)$ approximates at time $t = h$ the state $(u+a_l\mathbb{P}[(\kappa_l\cdot\nabla)\kappa_l],b+h^{-1/2}\sqrt{a_l}\kappa_l)$ up to an error of at most $C\sqrt h$, where $C > 0$ is independent of $(\nu,\rho)$. We fix $h$ such that
\[
  0<h<\frac{T}{9(M+1)},\qquad C\sqrt h<\frac{\varepsilon}{24(M+1)}.
\]
By \eqref{eq:UZ-uniform-bound}, the solutions $S(u,b+h^{-1/2}\sqrt{a_l}\kappa_l,0,0)$ are bounded in $X_{4,h}$, uniformly with respect to $(\nu,\rho)$, and we denote by $\alpha_h$ and $\beta_h$ the associated constants from \Cref{proposition:localws}. Next, by means of \Cref{theorem:ctrlMag}, we steer $(u,b)$ during a time interval of length less than $T/(9(M+1))$ to a state $(u^\sharp,b^\sharp)$ whose distance to $(u,b+h^{-1/2}\sqrt{a_l}\kappa_l)$ is less than
\[
  \min\!\left\{\alpha_h,\frac{\varepsilon}{24(M+1)\beta_h}\right\}.
\]
Then, we switch off the controls for a time interval of length $h$. By \eqref{eq:local-mhd-stability}, the solution starting from $(u^\sharp,b^\sharp)$ stays during this time interval within the distance $\varepsilon/(24(M+1))$ of $S(u,b+h^{-1/2}\sqrt{a_l}\kappa_l,0,0)$ and, by \eqref{equation:ctrlMag_c2} and \eqref{eq:local-mhd-persistence}, it is bounded in $H^4\times H^4$ uniformly with respect to $(\nu,\rho)$. Therefore, we can apply \Cref{theorem:ctrlMag} once more, again on a time interval of length less than $T/(9(M+1))$, in order to add $-h^{-1/2}\sqrt{a_l}\kappa_l$ to the magnetic field up to an error of at most $\varepsilon/(24(M+1))$. Denoting by $(u',b')$ the state reached at the end of these three time intervals, we arrive at
\begin{equation}\label{eq:conclusion-step-error}
 \|u'-u-a_l\mathbb{P}[(\kappa_l\cdot\nabla)\kappa_l]\|_{H^3}
          +\|b'-b\|_{H^3} < \frac{\varepsilon}{8(M+1)}.
\end{equation}
By \eqref{equation:ctrlMag_c2}, the states $(u',b')$ are bounded in $H^4\times H^4$ uniformly with respect to $(\nu,\rho)$, hence the procedure can be repeated. After $M$ such steps, starting from $(0,0)$, we apply \Cref{theorem:ctrlMag} a last time, during a time interval of length less than $T/(3(M+1))$, in order to add $B_1$ to the magnetic field up to an error of at most $\varepsilon/(8(M+1))$. Summing up the errors, the state reached at the resulting time $\tau_2<T/3$ belongs to the $\varepsilon/8$-neighborhood of $(\widetilde u_1,B_1)$.

{\bfseries\itshape Step 3.} The solutions to \eqref{equation:MHD} constructed in Step~2, which start from $(0,0)$ and are driven by \smash{$\widehat{\xi}$} and \smash{$\widehat{\eta}$}, are bounded in $X_{4,\tau_2}$ uniformly with respect to $(\nu,\rho)\in[0,\nu_0]\times[0,\rho_0]$. Indeed, on the time intervals where \Cref{theorem:ctrlMag} is applied, this follows from \eqref{eq:ctrlMag-hm-bound}, noting that the lengths of these intervals are fixed and that $\overline{y}_\delta$ is bounded for each fixed $\delta$; on the remaining time intervals, this was shown in Step~2. Let $\alpha_{\tau_2}$ and $\beta_{\tau_2}$ be the associated constants from \Cref{proposition:localws} and fix
\[
 0<\varepsilon_0\le\min\!\left\{\alpha_{\tau_2},\frac{\varepsilon}{8\beta_{\tau_2}}\right\}.
\]
Then, by \eqref{eq:local-mhd-stability}, the same controls~$\widehat{\xi}$ and~$\widehat{\eta}$ steer any $(\widehat{u}_0,\widehat{B}_0) \in H^4_{\sigma} \times H^4_{\sigma}$ that satisfies $\smash{\|\widehat{u}_0\|_{H^3} + \|\widehat{B}_0\|_{H^3} < \varepsilon_0}$ to the $\varepsilon/4$-neighborhood of $(\widetilde{u}_1, B_1)$ during the same time $\tau_2$.

Again, by the standard energy estimate for strong $H^3\times H^3$ solutions (see \Cref{proposition:localws}), we can fix $\widetilde{\varepsilon}_0$ such that any unforced solution to \eqref{equation:MHD} (with forces $\xi = 0$ and $\eta = 0$) starting from any $H^4_{\sigma}\times H^4_{\sigma}$ state contained in the $\widetilde{\varepsilon}_0$-ball of $(0,0)$ in $H^3\times H^3$ exists at least for the time $T$ with values in $H^4_{\sigma} \times H^4_{\sigma}$ and remains during this time in the $\varepsilon_0$-ball of $(0,0)$ in $H^3\times H^3$.

{\bfseries\itshape Step 4.}  Now, we construct the first steering stage that drives the original initial state sufficiently close to rest. To this end, we approximate $-u_0$ by
\[
	\widehat{u}_0 \coloneq \sum_{l=1}^{\widehat{M}}\widehat{a}_l \mathbb{P}[(\widehat{\kappa}_l \cdot \nabla)\widehat{\kappa}_l]
\]
such that
\[
	\|-u_0 - \widehat{u}_0\|_{H^3} < \widetilde{\varepsilon}_0/2
\]
for some $\smash{\widehat{M} \in \mathbb{N}}$, $\smash{\widehat{\kappa}_1, \dots, \widehat{\kappa}_{\widehat{M}} \in C^{\infty}_{\sigma}}$ and $\smash{\widehat{a}_1, \dots, \widehat{a}_{\widehat{M}} > 0}$ that are independent of $(\nu, \rho) \in [0, \nu_0] \times[0, \rho_0]$. Then, we combine Theorems~\ref{theorem:ctrlMag} and~\ref{therore:lcsMagVel} to obtain controls $\smash{\widetilde{\xi}}$ and $\smash{\widetilde{\eta}}$ which steer the solution to \eqref{equation:MHD} starting from the time $t = 0$ at state $(u_0, B_0)$ into the $\widetilde{\varepsilon}_0/2$-neighborhood of $(u_0 + \widehat{u}_0,0)$, and thus into the $\widetilde{\varepsilon}_0$-neighborhood of $(0,0)$ in $H^3\times H^3$ during a possibly short time $\tau_1 \in (0, T/3)$. This is achieved as in Step~2, with $M$ replaced by $\widehat{M}$ and $\varepsilon/(8(M+1))$ replaced by $\widetilde{\varepsilon}_0/(2(\widehat{M}+1))$, where $-B_0$ is added to the magnetic field at the end. 
	
{\bfseries\itshape Step 5.} The desired controlled trajectory is now obtained by using in \eqref{equation:MHD} the controls $\xi = \widetilde{\xi}$ and $\eta = \widetilde{\eta}$ on $[0, \tau_1]$, the controls $\xi = 0$ and $\eta = 0$ on $[\tau_1, T-\tau_2]$, and $\xi = \widehat{\xi}(t - T + \tau_2)$ and $\eta = \widehat{\eta}(t - T + \tau_2)$ on $[T-\tau_2, T]$. By Steps~3 and~4, the state at time $t = T-\tau_2$ belongs to $H^4_{\sigma} \times H^4_{\sigma}$ and to the $\varepsilon_0$-neighborhood of $(0,0)$, as required in Step~3 for applying the controls $\widehat{\xi}$ and $\widehat{\eta}$.

{\bfseries\itshape Step 6.}  The above steps yield controls $\xi$ and $\eta$ of the form \eqref{equation:localizedcontrol}~or~\eqref{equation:nonlocalizedcontrol}. To see this, let $t_1, \dots, t_{\aleph}$ and $h_1, \dots, h_{\aleph}$ be for some $\aleph \in \mathbb{N}$ fixed such that $[t_1, t_1 + h_1], \dots, [t_{\aleph}, t_{\aleph} + h_{\aleph}]$ are the time intervals on which \Cref{theorem:ctrlMag} is applied during the above control strategy. Then, define
\begin{align*}
	\alpha_0(t) & \coloneq  \frac{1}{\int_{\mathbb{T}^3} \chi(x) \, \mathrm d x}\sum_{j=1}^{\aleph} \mathbb{I}_{[t_j, t_j + h_j]}(t)h_j^{-2} \overline{y}_3' \left(h_j^{-1}(t-t_j)\right),\\
	\alpha_1(t) & \coloneq \sum_{j=1}^{\aleph} \mathbb{I}_{[t_j, t_j + h_j]}(t) h_j^{-1} \alpha_{1,j}\left(h_j^{-1}(t-t_j)\right), \\
	\alpha_2(t) & \coloneq \sum_{j=1}^{\aleph} \mathbb{I}_{[t_j, t_j + h_j]}(t) h_j^{-1} (t-t_j),
\end{align*}
where $\alpha_{1,1}, \dots, \alpha_{1,\aleph}\colon [0,1]\longrightarrow \mathbb{R}$ are the normalized control coefficients that are obtained in the proof of \Cref{theorem:ctrlMag} and used in the rescaled form $h_j^{-1}\alpha_{1,j}(h_j^{-1}(t-t_j))$ during the proof of \Cref{theorem:ctrlMag} on the intervals $[t_1, t_1 + h_1], \dots, [t_{\aleph}, t_{\aleph} + h_{\aleph}]$, respectively. In particular, $\alpha_0,\alpha_1\in L^2((0,T);\mathbb{R})$, and $\alpha_2$ is measurable with values in $[0,1]$. This provides the resulting control forces
\[
	\xi(t, x) = \alpha_0(t)\chi(x), \quad \eta(t, x) = \alpha_1(t) \nabla \times \left(\chi(x) \psi(\alpha_2(t), x) \right).
\]
For controls of the form \eqref{equation:nonlocalizedcontrol}, one can use the non-localized profile $\psi$ and control coefficients from \Cref{remark:strlincrtl} by taking $\overline{y} \equiv 0$. All control forces, as obtained above, are independent of $(\nu,\rho) \in [0,\nu_0]\times[0, \rho_0]$ and the velocity forcing can be localized via \Cref{remark:pressure}.
Finally, taking into account the approximation of the target states in Step~1, the choice of $\widetilde{u}_1$ in \eqref{equation:repwidetildeu1}, and Step~3, we obtain for the original target states $(u_1, B_1)$ the estimate
\[
	\begin{aligned}
 &\sup\limits_{(\nu,\rho) \in [0, \nu_0]\times [0, \rho_0]}
   \left(\|u^{\nu,\rho}(T, \cdot) - u_1\|_{H^3} + \|B^{\nu,\rho}(T, \cdot) - B_1\|_{H^3}\right)\\
 &\qquad\leq \frac{\varepsilon}{4}+\frac{\varepsilon}{4}+\frac{\varepsilon}{4}
        = \frac{3\varepsilon}{4} < \varepsilon.
 \end{aligned}
\]
\end{proof}

\appendix

\section{Density results}\label{section:density results}
Let $k \geq 0$ and recall that $\mathbb{P}$ denotes the Leray projection operator $H^k(\mathbb{T}^3;\mathbb{R}^3) \longrightarrow H^k_{\sigma}$, which is for periodic boundary conditions independent of $k  \geq 0$. Moreover, we denote the set of linear combinations of Lorentz force type terms with positive coefficients 
\[
\mathcal{F} \coloneq \left\{  \sum_{l=1}^Ma_l\mathcal{N}(\kappa_l) \, \big | \, M \in \mathbb{N}, a_1, \dots,a_M > 0, \kappa_1,\dots, \kappa_M \in C^{\infty}_{\sigma}\right\},
\]
where
\[
	\mathcal{N}(\kappa) \coloneq \mathbb{P}[(\kappa\cdot \nabla)\kappa]
\]
for any $\kappa \in H^2_{\sigma}$. 

The following density result can be obtained immediately from the basic properties of trigonometric functions. For convenience, we provide a brief version of the argument; see also \cite[Lemma 3.5]{NersesyanRissel2025B} and the references therein for some related computations.
\begin{proposition}\label{proposition:closspan}
	The set $\mathcal{F}$ is for each integer $k \geq 0$ dense in $H^k_{\sigma}$.
\end{proposition}
\begin{proof}
	Given any $\ell \in \mathbb{Z}^3 \setminus \{0\}$ and associated vectors $a, b \in \mathbb{R}^3$ and $p, q \in \mathbb{Z}^3 \setminus \{0\}$ satisfying
	\begin{equation}\label{equation:assumptionlabpq}
		a \cdot p = 0, \quad b \cdot q = 0, \quad \ell = p + q,
	\end{equation}
	one has
	\begin{equation}\label{equation:Nsincos}
		\begin{aligned}
			\Pi_{\ell} T_{a,b}^{p,q} \cos(\ell \cdot x) & = \mathcal{N}(a \sin (p \cdot x) + b\cos(q\cdot x)) \\
			& \quad + \mathcal{N}(a \cos(p \cdot x) + b\sin(q\cdot x)),\\
			\Pi_{\ell} T_{a,b}^{p,q} \sin(\ell \cdot x) & = \mathcal{N}(a \sin (p \cdot x) + b\sin(q\cdot x)) \\
			& \quad + \mathcal{N}(a \cos(p \cdot x) - b\cos(q\cdot x)),
		\end{aligned}
	\end{equation}
	where 
	\[
	\Pi_{\ell} \coloneq I_3 - \frac{\ell \otimes \ell}{|\ell|^2}, \quad 	T_{a,b}^{p,q} \coloneq T_{a,b}^{p,q}(\ell) \coloneq (a \cdot q) b + (b \cdot p) a.
	\]
Indeed, due to \eqref{equation:assumptionlabpq}, all terms that involve only one of the two frequencies vanish; for instance, $(a\sin(p\cdot x)\cdot\nabla)(a\sin(p\cdot x)) = 0$. Concerning the mixed terms in the first identity, both vectors $(a\cdot q)b$ and $(b\cdot p)a$ are multiplied by
\[
  -\sin(p\cdot x)\sin(q\cdot x)+\cos(p\cdot x)\cos(q\cdot x)
    =\cos(\ell\cdot x),
\]
and in the second identity by $\sin(p\cdot x)\cos(q\cdot x)+\cos(p\cdot x)\sin(q\cdot x)=\sin(\ell\cdot x)$. It remains to note that $\mathbb{P}(c\cos(\ell\cdot x)) = \Pi_\ell c \cos(\ell\cdot x)$ for all $c \in \mathbb{R}^3$, and likewise with the sine.
	Denoting by $\ell^{\perp}$ the orthogonal complement of $\operatorname{span}\{\ell\}$ in~$\mathbb{R}^3$, any $c \in \ell^{\perp}$ admits a representation of the form
	\begin{equation}\label{equation:spanellperp}
		c = c_1 T_{a_1, b_1}^{p_1, q_1}	+ c_2 T_{a_2, b_2}^{p_2, q_2} = T_{a_1, c_1 b_1}^{p_1, q_1}	+ T_{a_2, c_2  b_2}^{p_2, q_2} 
	\end{equation}
for some $c_1,c_2\in\mathbb R$ and vectors $(a_1,b_1,p_1,q_1)$ and $(a_2,b_2,p_2,q_2)$ satisfying \eqref{equation:assumptionlabpq}. More precisely, one can take $p_1, p_2 \in \mathbb{Z}^3$ such that $\{p_1, p_2, \ell\}$ is a linearly independent family and then fix
	\[
		q_i \coloneq \ell - p_i, \quad a_i \coloneq \ell - \frac{\ell \cdot p_i}{|p_i|^2}p_i, \quad b_i \coloneq p_i \times \ell,
	\]
for $i = 1,2$. Then, $a_i\cdot p_i=0$ and $b_i$ is orthogonal to both $p_i$ and $q_i=\ell-p_i$, hence
\[
  a_i\cdot q_i=a_i\cdot\ell=|a_i|^2>0,
  \qquad \Pi_\ell T_{a_i,b_i}^{p_i,q_i}
      =T_{a_i,b_i}^{p_i,q_i}=|a_i|^2 b_i .
\]
Moreover, $b_1$ and $b_2$ are linearly independent, since $\lambda b_1+\mu b_2 = (\lambda p_1+\mu p_2)\times\ell = 0$ implies $\lambda=\mu=0$. Thus, $b_1$ and $b_2$ span $\ell^\perp$, which shows the first equality in \eqref{equation:spanellperp}; the second one holds since $T_{a,b}^{p,q}$ is linear in $b$. Hence, given any $c \in \ell^{\perp}$, it follows from \eqref{equation:Nsincos} that
	\begin{align*}
		c \cos(\ell \cdot x) & = T_{a_1, c_1 b_1}^{p_1, q_1}\cos(\ell \cdot x)	+ T_{a_2, c_2  b_2}^{p_2, q_2} \cos(\ell \cdot x)\\
		& = \mathcal{N}(a_1 \sin (p_1 \cdot x) + c_1b_1\cos(q_1\cdot x)) \\
		& \quad + \mathcal{N}(a_1 \cos(p_1 \cdot x) + c_1b_1\sin(q_1\cdot x))\\
		& \quad + \mathcal{N}(a_2 \sin (p_2 \cdot x) + c_2b_2\cos(q_2\cdot x)) \\
		& \quad + \mathcal{N}(a_2 \cos(p_2 \cdot x) + c_2b_2\sin(q_2\cdot x)),
	\end{align*}
and an analogous expansion can be obtained for $c \sin(\ell \cdot x)$. Since $c_1, c_2 \in \mathbb{R}$ are arbitrary and $\mathcal{F}$ is closed under addition, all divergence-free trigonometric polynomials with zero mean belong to $\mathcal{F}$, which completes the proof.
\end{proof}

Recall from \eqref{equation:X} and \eqref{equation:DefHi} the recursively defined increasing sequence of spaces $(\mathcal{H}_n)_{n \in \mathbb{N}_0}$ given by
\begin{align*}
	\mathcal{H}_0 & = \operatorname{span}_{\mathbb{R}}\{X_1\}, \\ \mathcal{H}_{n+1} & = \mathcal{H}_n + \operatorname{span}_{\mathbb{R}} \left\{ \nabla \times (X \times X_i) \, | \, X \in \mathcal{H}_n, 1 \leq i \leq 6 \right\},
\end{align*}
where
\begin{equation*}
	\begin{aligned}
		X_1(x) & = \cos (x_1)e_2, &
		X_2(x) & = \sin (x_1)e_2, &
		X_3(x) & = \cos (x_2)e_3,\\
		X_4(x) & = \sin (x_2)e_3, &
		X_5(x) & = \cos (x_3)e_1, &
		X_6(x) & = \sin (x_3)e_1.
	\end{aligned}
\end{equation*}
As the following proposition demonstrates, the collection of all finite linear combinations of elements from  $\cup_{i=0}^{\infty} \mathcal{H}_i$ is dense in $H^s_{\sigma}$ for each $s \geq 0$.
\begin{proposition}\label{proposition:uniondense}
	For any $s \geq 0$, the union $\cup_{i=0}^{\infty} \mathcal{H}_i$ contains a complete orthogonal Fourier basis of the separable Hilbert space $H^s_{\sigma}$.
\end{proposition}
\begin{proof}
	The collection of vector fields $a \sin(p \cdot x)$ and $a \cos(p \cdot x)$ with $p \in \mathbb{Z}^3\setminus\{0\}$ and $a \in p^{\perp}$ contains a complete orthogonal Fourier basis of $H^s_{\sigma}$. Thus, the assertion will follow by proving that
\begin{equation}\label{eq:appendix-depth}
a \sin(p \cdot x) , a \cos(p \cdot x) \in \mathcal{H}_{8 + |p_1-1| + |p_2-1| + |p_3-1|}
\end{equation}
	for any $p \in \mathbb{Z}^3\setminus\{0\}$ and $a \in p^{\perp}$. To this end, we argue by induction on $n = |p_1-1| + |p_2-1| + |p_3-1|$.
	
{\bfseries\itshape Induction base.} We consider the case $n = 0$. By using standard vector calculus and trigonometric identities, it can be proved that
	\begin{equation*}
		a \cos(x_1 + x_2 + x_3)\in \mathcal{H}_8, \quad a  \sin(x_1 + x_2 + x_3) \in \mathcal{H}_8
	\end{equation*}
	for all $a \in (1,1,1)^{\perp}$. To see this, first note that
	\begin{equation}\label{eq:appendix-first-products}
\begin{aligned}
		e_3 \cos^2 x_1 \cos x_2 & = \nabla \times (\nabla \times (X_1 \times X_3)\times X_1) \in \mathcal{H}_2, \\
		e_3 \cos^2 x_1 \sin x_2 & = \nabla \times (\nabla \times (X_1 \times X_4)\times X_1) \in \mathcal{H}_2.
	\end{aligned}
\end{equation}
	Next, observe that any smooth divergence-free vector field $v$ satisfies
\begin{equation}\label{eq:appendix-double-curl}
\partial_1^2 v = \nabla \times (\nabla \times (v \times X_5) \times X_5) + \nabla \times (\nabla \times (v \times X_6) \times X_6).
\end{equation}
Indeed, for $X=f(x_3)e_1$, one has $\nabla\times(v\times X)=f\partial_1v-f'v_3e_1$ and thus
\[
  \nabla\times\big((\nabla\times(v\times X))\times X\big)
   = f^2\partial_1^2v-2ff'(\partial_1v_3)e_1;
\]
taking $f=\cos x_3$ and $f=\sin x_3$, and adding the results, gives \eqref{eq:appendix-double-curl}. This implies that the function
	\begin{align*}
		e_3 \cos x_2 & = (e_3 \cos x_2) (2 \cos^2 x_1 + 2^{-1} \partial_1^2(\cos^2 x_1)) \\
		& = 2 e_3 \cos x_2 \cos^2 x_1 \\
		& \quad + 2^{-1} \nabla \times (\nabla \times ((\cos x_2  \cos^2 x_1)e_3 \times X_5) \times X_5)\\
		& \quad + 2^{-1} \nabla \times (\nabla \times ((\cos x_2  \cos^2 x_1)e_3 \times X_6) \times X_6)
	\end{align*}
belongs to $\mathcal H_4$. An analogous calculation shows that $e_3 \sin x_2 \in \mathcal{H}_4$.
The subsequent steps rely on the following observation. Let $q \in \mathbb{Z}^3 \setminus \{0\}$, $b\in q^\perp$, $j \in \{1,2,3\}$, $\sigma\in\{-1,1\}$, and $p \coloneq q-\sigma e_j$, where indices are understood modulo $3$ (that is, $e_4=e_1$). Then, $\nabla \times ((b\times e_{j+1})\sin(p\cdot x))$ equals $\cos(p\cdot x)$ times the vector
\begin{equation}\label{eq:appendix-curl-vector}
\begin{aligned}
 p\times(b\times e_{j+1})
   &= (p\cdot e_{j+1})b-(p\cdot b)e_{j+1} \\
   &= q_{j+1}b+\sigma b_j e_{j+1},
\end{aligned}
\end{equation}
and $-\nabla \times ((b\times e_{j+1})\cos(p\cdot x))$ equals $\sin(p\cdot x)$ times the same vector. Moreover, when $\sin(p\cdot x)$ and $\cos(p\cdot x)$ are written in terms of $\sin(q\cdot x)$, $\cos(q\cdot x)$, $\sin(x_j)$, and $\cos(x_j)$, these two expressions are of the form $\nabla\times(Y \times X_{2j-1}) + \nabla\times(\widetilde{Y} \times X_{2j})$, where $Y$ and $\widetilde{Y}$ are multiples of $b\sin(q\cdot x)$ and $b\cos(q\cdot x)$. Applying this with $q=(0,1,0)$, $b=e_3$, $j=1$, and $\sigma=-1$, in which case $p = (1,1,0)$ and the vector in \eqref{eq:appendix-curl-vector} is $e_3$, we get
	\begin{align*}
		e_3 \cos(x_1 + x_2) & = \nabla \times ((e_3 \sin x_2) \times X_1 + (e_3 \cos x_2) \times X_2) \in \mathcal{H}_5,\\
		e_3 \sin(x_1 + x_2) & = \nabla \times (-(e_3 \cos x_2) \times X_1 + (e_3 \sin x_2) \times X_2) \in \mathcal{H}_5.
	\end{align*}
Similarly, for $q=(1,1,0)$, $b=e_3$, and $\sigma=-1$, the choice $j=1$ gives $p=(2,1,0)$ with the vector $e_3$ in \eqref{eq:appendix-curl-vector}, while $j=3$ gives $p=(1,1,1)$ with the vector $e_3-e_1$. This further implies
	\begin{align*}
		& e_3\cos(2x_1 + x_2) \\
		& = \nabla \times ((e_3 \sin(x_1 + x_2)) \times X_1+ (e_3 \cos(x_1 + x_2)) \times X_2) \in \mathcal{H}_6,\\
		& e_3\sin(2x_1 + x_2) \\
		& = \nabla \times (-(e_3 \cos(x_1 + x_2)) \times X_1+ (e_3 \sin(x_1 + x_2)) \times X_2) \in \mathcal{H}_6
	\end{align*}
	and
	\begin{align*}
		& (e_3 - e_1)\cos(x_1 + x_2 + x_3) \\
		& = \nabla \times ((e_3 \sin(x_1 + x_2)) \times X_5+ (e_3 \cos(x_1 + x_2)) \times X_6) \in \mathcal{H}_6,\\
		& (e_3 - e_1)\sin(x_1 + x_2 + x_3) \\
		& = \nabla \times (-(e_3 \cos(x_1 + x_2)) \times X_5+ (e_3 \sin(x_1 + x_2)) \times X_6) \in \mathcal{H}_6.
	\end{align*}
Likewise, for $q=(2,1,0)$, $b=e_3$, $j=3$, and $\sigma=-1$, one has $p=(2,1,1)$ with the vector $2e_3-e_1$ in \eqref{eq:appendix-curl-vector}. Thus, one has
	\begin{align*}
		& \begin{multlined}
			(2e_3-e_1) \cos(2x_1 + x_2 + x_3) \\ = \nabla \times ((e_3 \sin(2x_1 + x_2))\times X_5 + (e_3\cos(2x_1 +x_2))\times X_6) \in \mathcal{H}_7,
		\end{multlined}\\
		& \begin{multlined}
			(2e_3-e_1) \sin(2x_1 + x_2 + x_3) \\ = \nabla \times (-(e_3 \cos(2x_1 + x_2))\times X_5 + (e_3\sin(2x_1 +x_2))\times X_6) \in \mathcal{H}_7.
		\end{multlined}
	\end{align*}
Finally, for $q=(2,1,1)$, $b=2e_3-e_1 \in q^{\perp}$, $j=1$, and $\sigma=1$, one has $p=(1,1,1)$ and the vector in \eqref{eq:appendix-curl-vector} is $2e_3-e_1-e_2$. As a result, the two functions
	\begin{multline*}
		(2e_3 - e_1 - e_2)\cos(x_1 + x_2 + x_3) \\ 
		\begin{aligned}
			& = \nabla \times (((2e_3-e_1)\sin(2x_1+x_2+x_3))\times X_1)\\
			& \quad - \nabla\times (((2e_3-e_1)\cos(2x_1+x_2+x_3))\times X_2)
		\end{aligned}
	\end{multline*}
	and
	\begin{multline*}
		 (2e_3 - e_1 - e_2)\sin(x_1 + x_2 + x_3) \\ 
		\begin{aligned}
			& = \nabla \times (-((2e_3-e_1)\cos(2x_1+x_2+x_3))\times X_1) \\
			& \quad - \nabla \times (((2e_3-e_1)\sin(2x_1+x_2+x_3))\times X_2)
		\end{aligned}
	\end{multline*}
	both belong to $\mathcal{H}_8$. Since $(e_3-e_1)$ and $(2e_3 - e_1  - e_2)$ are linearly independent elements of the two-dimensional vector space $(1,1,1)^{\perp}$, this concludes the assertion for $n=0$.
	
	{\bfseries\itshape Induction assumption.} Let $n \in \mathbb{N}_0$ and assume the asserted statement holds for any $p = (p_1,p_2,p_3) \in \mathbb{Z}^3 \setminus \{0\}$ with $|p_1-1| + |p_2-1| + |p_3-1| \leq n$.

{\bfseries\itshape Induction step.} Fix arbitrary $p  \in \mathbb{Z}^3 \setminus \{0\}$ with $|p_1-1| + |p_2-1| + |p_3-1| = n+1$. 
There exists $j \in \{1,2,3\}$ with $p_j \neq 1$ and $p_{j+1} \neq 0$, where $j+1$ is understood modulo $3$. Indeed, if all components of $p$ are nonzero, one can take any $j$ with $p_j \neq 1$, which exists due to $n + 1 > 0$; otherwise, since $p \neq 0$, there is $j$ with $p_j = 0$ and $p_{j+1} \neq 0$. Now, we define
	\[
	q \coloneq p + \sigma e_j, \quad \sigma \coloneq \operatorname{sgn}(1 - p_j),
	\]
so that $q_{j+1} = p_{j+1} \neq 0$, in particular $q  \in \mathbb{Z}^3 \setminus \{0\}$, and $|q_1-1| + |q_2-1| + |q_3-1| = n$.
	By the induction hypothesis, it holds $r \sin(q \cdot x) , r \cos(q \cdot x) \in \mathcal{H}_{8 + n}$ for each $r \in q^{\perp}$. Given any fixed $a \in p^{\perp}$, we take
	\[
	b \coloneq \frac{a}{q_{j+1}} - \frac{\sigma a_j}{q^2_{j+1}} e_{j+1},
	\]
noting that $a\cdot q=\sigma a_j$ due to $a \cdot p = 0$, and thus
\[
 b\cdot q=\frac{\sigma a_j}{q_{j+1}}
       -\frac{\sigma a_j q_{j+1}}{q_{j+1}^2}=0,
 \qquad b_j=\frac{a_j}{q_{j+1}}.
\]
In particular, the vector in \eqref{eq:appendix-curl-vector} equals $q_{j+1}b+\sigma b_j e_{j+1}=a$. In view of the trigonometric identities
	\begin{equation}\label{eq:appendix-trig-identities}
\begin{aligned}
		\sin(p \cdot x)  & =  \sin(q\cdot x) \cos(x_j) - \sigma \cos(q\cdot x) \sin(x_j),\\
		\cos(p \cdot x)  & =  \cos(q\cdot x) \cos(x_j) + \sigma \sin(q\cdot x) \sin(x_j),\\
		a \cos (p \cdot x) & = \nabla \times \left((b \times e_{j+1})\sin(p\cdot x)\right),\\
		a \sin (p \cdot x) & = - \nabla \times \left((b \times e_{j+1})\cos(p\cdot x)\right),
	\end{aligned}
\end{equation}
it follows that
	\begin{align*}
		a \cos(p\cdot x) & = \nabla \times \left((b \sin(q\cdot x)) \times X_{2j-1} - \sigma(b\cos(q\cdot x)) \times X_{2j}\right) \\
		& \in \mathcal{H}_{8+n+1},\\
		a \sin (p\cdot x) & = \nabla \times \left((-b \cos(q\cdot x)) \times X_{2j-1} - \sigma(b\sin(q\cdot x)) \times X_{2j}\right) \\
		&  \in \mathcal{H}_{8+n+1},
	\end{align*}
where we used $b\in q^\perp$, the induction hypothesis, and \eqref{equation:DefHi}. This completes the proof by induction.
\end{proof}

\bigskip

\section*{Acknowledgments}

N.~De Nitti is a member of the Gruppo Nazionale per l'Analisi Matematica,
la Probabilit\`a e le loro Applicazioni (GNAMPA) of the Istituto Nazionale
di Alta Matematica (INdAM) and has been partially supported by the
INdAM--GNAMPA 2026 Project \textit{Modelli non-locali in fluidodinamica,
traffico ed elasticit\`a} (CUP~E53C25002010001). He also acknowledges the
support of the Italian Ministry of University and Research through
the ``Dipartimenti di Eccellenza'' Programme, Law 232/2016
(CUP~D94I18000260001).

M.~Rissel has been supported by the National Natural Science
Foundation of China (Grant No. 12571156 and Grant No. W2633024) and by a start-up grant from ShanghaiTech University. 

\medskip 
\paragraph{Use of AI tools and project history.} This project started in 2025 with a roughly complete concept. During the completion stage of the project, OpenAI's GPT-6.2~Astra and Anthropic's Claude Opus~5.5 assisted in preparing the figures and revising the manuscript, allowing us to improve some of the arguments within their original scope. In particular, a simplification in the proof of \Cref{proposition:uniondense} allowed us to reduce the number of spatial control profiles in the auxiliary induction equation from six to one. The obstruction to exact controllability in the introduction was also simplified. 

\bibliographystyle{alpha}
\bibliography{MHD-refs.bib}

\vfill 
\end{document}